\documentclass{article}
\usepackage{amsmath}
\usepackage{amssymb}
\usepackage{amsthm}
\usepackage{authblk}
\usepackage{float}
\usepackage{mathtools}
\usepackage{subcaption}
\usepackage{tikz}
\usetikzlibrary{calc}
\usetikzlibrary{arrows.meta}
\usepackage[top=3cm,bottom=3cm,left=3cm,right=3cm]{geometry}

\newtheorem{lemma}{Lemma}

\newtheorem{theorem}{Theorem}

\title{A Localized Multiscale Hybrid Schwarz Preconditioner for Heterogeneous Darcy Flow}

\author[a]{Wei Xie}
\author[a]{Eric Chung}
\author[b]{Shubin Fu}
\affil[a]{Department of Mathematics, The Chinese University of Hong Kong, Shatin, Hong Kong SAR, China}
\affil[b]{Eastern Institute of Technology, Ningbo, Zhejiang, 315200, China}
\date{}

\begin{document}

\maketitle

\renewcommand{\thefootnote}{}
\footnotetext{E-mail addresses: 
wxie@math.cuhk.edu.hk (Wei Xie), 
tschung@math.cuhk.edu.hk (Eric Chung),
sfu@eitech.edu.cn (Shubin Fu)}
\renewcommand{\thefootnote}{\arabic{footnote}}

\begin{abstract}
High permeability contrast can slow iterative pressure solves
for Darcy flow. We develop a two-level hybrid Schwarz
preconditioner for the pressure Schur complement of a locally
conservative multipoint flux mixed finite element discretization.
A spectral auxiliary pressure space is used to formulate energy
minimization problems for the coarse basis functions. The same
augmented energy defines residual correctors with sources
restricted to individual coarse blocks. We localize both
constructions on oversampled patches and couple the symmetrized
residual correction with a Galerkin coarse solve. We prove that
the ideal preconditioner is the exact inverse of the pressure
operator. A vertex decomposition of the Schur energy yields
exponential localization estimates for both components. These
estimates give quantitative conditions for positive definiteness
of the localized preconditioner and bounds on the spectrum of the
preconditioned pressure operator. 
Numerical experiments show that increasing the oversampling depth
reduces iteration counts. At high contrast, with a suitable
oversampling depth, the proposed method also reduces the time spent
in the iterative solve compared with two-level additive Schwarz.
\end{abstract}

\section{Introduction}

Partial differential equations with highly heterogeneous
coefficients arise in a wide range of applications, including
heat transfer, flow in porous media, elasticity in composite
materials, and wave propagation. These coefficients may vary
over multiple spatial scales and exhibit high contrast.
Resolving such variations typically requires fine computational
meshes, leading to large linear systems that may also be
poorly conditioned. These computational challenges have
motivated the development of multiscale methods and
efficient iterative solvers.

Effective coarse-scale models provide a means of
describing the macroscopic behavior of heterogeneous
media without resolving all fine-scale features.
Homogenization theory and numerical 
upscaling provide analytical and computational tools for
this purpose \cite{allaire1992homogenization, hornung1997homogenization,
cao2002multiscale, wu2002analysis, owhadi2007metric}.
The heterogeneous multiscale method couples
macroscopic discretizations with local microscopic
computations, such as those performed on sampling
domains around quadrature points in finite element
formulations
\cite{weinan2003heterognous, ming2005analysis,
abdulle2012heterogeneous}.
Multicontinuum homogenization introduces multiple
macroscopic variables to represent distinct continua
of the medium and derives coupled coarse-scale equations,
with effective coefficients determined by constrained
local problems
\cite{efendiev2023multicontinuum, chung2024multicontinuum,
xie2025multicontinuum, xie2026hierarchical}.

A complementary approach constructs coarse approximation
spaces using locally computed multiscale basis functions.
Representative examples include generalized finite element
methods (GFEM), multiscale finite element methods (MsFEM),
generalized multiscale finite element methods (GMsFEM),
localized orthogonal decomposition (LOD),
wavelet-based edge multiscale finite element methods
(WEMsFEM), constraint energy minimizing generalized
multiscale finite element methods (CEM-GMsFEM), 
non-local multi-continua (NLMC) approach,
multiscale spectral generalized finite element (MS-GFEM), and
localized subspace iteration (LSI) methods;
see, e.g., \cite{babuska1983generalized, hou1997multiscale,
huang2001partition, chen2003mixed, ma2022novel,
efendiev2013generalized, chung2015mixed,
maalqvist2014localization, yang2020online,
chen2021exponential, fu2019edge,
chung2018constraint, chung2018non, guan2025localized}.
These basis functions incorporate information about the
heterogeneous differential operator through local fine-scale
computations and are coupled to approximate the global
solution on a coarse mesh.
The resulting approximation retains fine-scale information
through the basis functions while requiring substantially
fewer global unknowns than a fully resolved discretization.

Multigrid \cite{bramble1990parallel, briggs2000multigrid, xu2017algebraic}
and domain decomposition (DD) methods
\cite{chan1994domain, xu1998some, toselli2004domain}
provide established frameworks for the iterative solution
of fine-scale discrete systems.
Coarse corrections address error components that are poorly
reduced by smoothing in multigrid or by local subdomain
solves in DD.
For problems with highly heterogeneous coefficients,
these error components can depend strongly on the
fine-scale coefficient distribution.
The coarse space must therefore approximate them effectively
to achieve convergence that is robust with respect to
coefficient contrast.

To construct coarse spaces with the required approximation
properties, local multiscale basis functions have been
incorporated into two-level preconditioners.
Previous studies have developed MsFEM-based coarse spaces
\cite{aarnes2002multiscale} and spectral coarse spaces
constructed using GMsFEM and related local eigenvalue
approaches \cite{galvis2010domain, fu2024adaptive}.
LOD approximation spaces have also been employed for this
purpose \cite{lu2025two}, as have spaces constructed by MS-GFEM \cite{strehlow2026fast}.
Coarse spaces constructed using CEM-GMsFEM combine spectral
auxiliary information with constrained energy minimization
on oversampled regions to obtain localized multiscale coarse
basis functions
\cite{galvis2017overlapping, wang2020two}.

Local conservation and accurate flux approximation are
important for preserving physical balance laws in simulations
of flow and diffusion in heterogeneous media.
Mixed finite element methods \cite{boffi2013mixed} and finite
volume methods \cite{versteeg1995introduction} provide
established frameworks for conservative discretization.
Multiscale methods based on mixed formulations
\cite{chen2003mixed, chung2015mixed, chung2018constraintmixed, alber2025mixed}
and multiscale finite volume methods
\cite{jenny2003multi, jenny2005adaptive} have also been
developed for conservative coarse-scale simulation.
Suitable numerical quadrature can permit local flux elimination
in mixed finite element discretizations, reducing the
saddle-point system to a cell-centered scalar system.
Such formulations are closely related to finite volume
schemes based on two-point and multipoint flux
approximations (TPFA and MPFA); see, e.g.,
\cite{arbogast1997mixed, wheeler2006multipoint,
klausen2006convergence, lipnikov2009local,
ingram2010multipoint}
and the references therein.
These discretizations have been combined with GMsFEM to
construct multiscale pressure approximations and develop
adaptive enrichment strategies
\cite{chen2020generalized, he2021adaptive, he2021generalized,
he2024online, xie2027residual}.
Multiscale coarse spaces have also been used in domain
decomposition and multigrid preconditioners for fine-grid
pressure systems \cite{yang2019two, fu2024efficient, ye2024robust,
ye2025highly, fu2026nested}.

In this work, we construct a two-level hybrid Schwarz preconditioner for the
pressure Schur complement arising from the MFMFE discretization
of Darcy flow. On each coarse block, we solve a generalized
eigenvalue problem and retain low-energy pressure modes, which
collectively span the auxiliary space. Using this space, we
define the ideal multiscale basis functions by energy minimization
over the full domain. The ideal residual correctors use the
associated bilinear form, with each right-hand side given by the
restriction of the residual to a single coarse block.
We localize each problem to an oversampled patch formed by adding
layers of neighboring coarse blocks around its target block.
The localized basis functions span the Galerkin coarse space
used for the global correction, and the sum of the localized
residual correctors defines the residual correction operator.
Since this operator is generally nonsymmetric, we use a symmetric
modification in the hybrid coupling. After the coarse solve, we
apply the modified operator to the remaining residual and project
the resulting correction onto the energy-orthogonal complement
of the coarse space, thereby preserving the component resolved
by the coarse solve.

We first prove that the ideal hybrid preconditioner is the exact
inverse of the pressure Schur complement. The coarse solve recovers
the component of the solution in the ideal coarse space, and the
projected residual correction recovers the component in its
energy-orthogonal complement.
To analyze the localized construction in the piecewise constant
pressure space, we use the vertex decomposition of the Schur energy
to derive discrete cutoff and lifting estimates. We show that the
localization errors of the multiscale basis functions and residual
correctors decay exponentially with their respective oversampling
depths. By controlling how these errors accumulate in the assembled
operators, we obtain a condition-number bound with separate
contributions from coarse-space and residual-corrector localization.
Sufficient oversampling in both constructions ensures positive
definiteness, and the bound approaches one as both oversampling
depths increase.
The MFMFE discretization extends the CEM-based hybrid strategy of
\cite{galvis2017overlapping} to a locally conservative mixed
formulation. The Darcy flux reconstructed from the converged
pressure satisfies the discrete mass balance on each fine-grid
element. Numerical experiments in two and three dimensions show
that increasing oversampling reduces the iteration counts and
brings the convergence behavior of the localized preconditioner
closer to that of the ideal preconditioner.

The remainder of the paper is organized as follows.
Section~\ref{sec:preliminaries} introduces the model problem,
its MFMFE discretization, and the pressure Schur complement.
Section~\ref{sec:dd} presents the ideal and localized
multiscale preconditioners.
Section~\ref{sec:analysis} establishes the exactness of
the ideal preconditioner and derives localization estimates
and spectral bounds for the localized construction.
Numerical experiments are presented in
Section~\ref{sec:numerical_examples}, followed by
concluding remarks.

\section{Preliminaries}
\label{sec:preliminaries}

Let \(\Omega\subset\mathbb R^d\), \(d\in\{2,3\}\), be a bounded,
connected polytopal domain with Lipschitz boundary.
We consider the Darcy problem
\begin{equation}
\begin{aligned}
\mathbb K^{-1}\mathbf u+\nabla p&=0
&\text{in}~\Omega,
\\
\operatorname{div}\mathbf u&=f
&\text{in}~\Omega,
\end{aligned}
\label{eq:pde_Darcy}
\end{equation}
subject to \(p=0\) on \(\partial\Omega\).
Here \(\mathbf u\) and \(p\) denote the velocity and pressure,
respectively, and \(f\in L^2(\Omega)\) is the source term.
The permeability tensor
\(\mathbb K\in[L^\infty(\Omega)]^{d\times d}\) is symmetric and
uniformly positive definite and may exhibit high contrast.
Throughout, \((\cdot,\cdot)\) denotes the \(L^2(\Omega)\) inner
product for scalar or vector fields.

Set \(\mathbf V=H(\operatorname{div};\Omega)\) and \(Q=L^2(\Omega)\).
The mixed formulation is to find
\((\mathbf u,p)\in\mathbf V\times Q\) such that
\[
\begin{aligned}
(\mathbb K^{-1}\mathbf u,\mathbf v)
-(p,\operatorname{div}\mathbf v)
&=0,
&\forall\mathbf v\in\mathbf V,
\\
(\operatorname{div}\mathbf u,q)
&=(f,q),
&\forall q\in Q.
\end{aligned}
\]

Let \(\mathcal T_h\) be a conforming, shape-regular partition of
\(\Omega\) into quadrilaterals for \(d=2\) or hexahedra for \(d=3\),
and set
\(h=\max_{\tau\in\mathcal T_h}\operatorname{diam}\tau\).
We use BDM$_1$ velocity elements in two dimensions and enhanced
BDDF$_1$ velocity elements in three dimensions, mapped from the
reference element by the contravariant Piola transform.
Let \(\mathbf V_h\subset\mathbf V\) denote the resulting conforming
velocity space, paired with the cellwise constant pressure space
\[
 Q_h=P_0(\mathcal T_h)
 =\{q\in L^2(\Omega):q|_\tau\text{ is constant for each }
 \tau\in\mathcal T_h\}.
\]
Let \((\mathbf u_h,p_h)\in\mathbf V_h\times Q_h\) denote the
discrete velocity and pressure.
The algebraic system for the mixed discretization has the form
\[
\begin{bmatrix}
M&-B^T\\
-B&0
\end{bmatrix}
\begin{bmatrix}u\\p\end{bmatrix}
=
\begin{bmatrix}0\\-b\end{bmatrix},
\]
where \(u\) and \(p\) are the coefficient vectors of
\(\mathbf u_h\) and \(p_h\), respectively, \(M\) is the velocity
mass matrix, \(B\) is the discrete divergence matrix, and \(b\)
is the pressure load vector.

To allow local velocity elimination, we evaluate the mapped
velocity mass form by the reference-element vertex trapezoidal
rule, yielding the multipoint flux mixed finite element (MFMFE)
method; see \cite{wheeler2006multipoint, ingram2010multipoint}.
With this quadrature and a vertex-based ordering, \(M\) is block
diagonal with symmetric positive definite blocks.
The velocity unknowns can therefore be eliminated locally,
yielding the pressure Schur complement system
\begin{equation}
 Ap=b,\qquad A\coloneqq BM^{-1}B^T.
 \label{eq:pressure_schur_system}
\end{equation}
The velocity is recovered by \(u=M^{-1}B^Tp\).
The discrete inf--sup condition implies that \(B\) has full row
rank, and hence \(A\) is symmetric positive definite.
We identify pressure functions with their coefficient vectors
and define the energy inner product
\[
 a(p,q)\coloneqq q^TAp,\qquad p,q\in Q_h.
\]

We consider a two-level hybrid Schwarz preconditioner for
\eqref{eq:pressure_schur_system} of the form
\begin{equation}
 P^{-1}
 \coloneqq A_0^{-1}
 +(I-A_0^{-1}A)
 \left(\sum_{i=1}^{N_c}A_i^{-1}\right)
 (I-AA_0^{-1}),
 \label{eq:hybrid_schwarz}
\end{equation}
where \(A_0^{-1}\) denotes the Galerkin coarse correction,
\(A_i^{-1}\) denotes the residual correction associated with
the \(i\)th coarse block, \(N_c\) is the number of coarse blocks,
and \(I\) is the identity.
The residual corrections are combined additively and coupled
multiplicatively with the coarse correction;
see \cite{toselli2004domain}.
The factor \(I-AA_0^{-1}\) forms the residual after the coarse
correction, while \(I-A_0^{-1}A\) projects the assembled correction
onto the \(a\)-orthogonal complement of the coarse space.
The coarse space and residual correction operators, together
with their localized counterparts, are constructed in
Section~\ref{sec:dd}.

\section{The multiscale preconditioner}\label{sec:dd}

We construct a two-level hybrid Schwarz preconditioner for
\eqref{eq:pressure_schur_system}. Local spectral problems define an
auxiliary space that captures the low-energy pressure modes.
Using this space, we first introduce an ideal preconditioner based
on relaxed energy minimization and residual correction.
We then localize both constructions on oversampling patches.

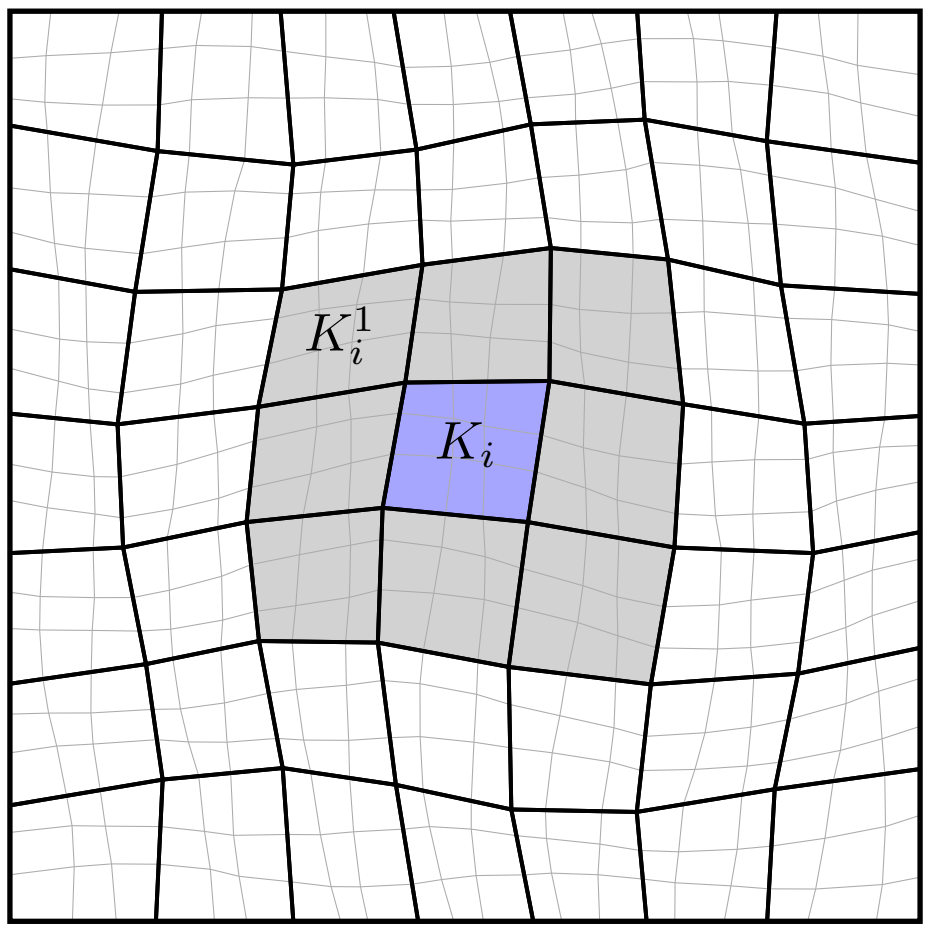
\begin{figure}[htb]
\centering
\begin{tikzpicture}[x=0.86cm,y=0.86cm]
% Coarse-grid vertices; the outer boundary remains square.
\foreach \i in {0,...,7}{
\foreach \j in {0,...,7}{
\pgfmathsetmacro{\xx}{
\i + (\i==0 || \i==7 ? 0 : 0.18*sin(43*\i+61*\j))
}
\pgfmathsetmacro{\yy}{
\j + (\j==0 || \j==7 ? 0 : 0.18*sin(67*\i-37*\j))
}
\coordinate (C-\i-\j) at (\xx,\yy);
}
}
% Subdivide each coarse cell into 3 x 3 fine quadrilaterals.
\foreach \i in {0,...,6}{
\pgfmathtruncatemacro{\ip}{\i+1}
\foreach \j in {0,...,6}{
\pgfmathtruncatemacro{\jp}{\j+1}
\foreach \a in {0,...,3}{
\pgfmathtruncatemacro{\mm}{3*\i+\a}
\foreach \b in {0,...,3}{
\pgfmathtruncatemacro{\nn}{3*\j+\b}
\pgfmathsetmacro{\uu}{
\a/3 + (\a==0 || \a==3 ? 0 :
0.10*sin(41*\i+29*\nn+71*\a))
}
\pgfmathsetmacro{\vv}{
\b/3 + (\b==0 || \b==3 ? 0 :
0.10*sin(37*\j+31*\mm+43*\b))
}
\coordinate (B) at
($(C-\i-\j)!\uu!(C-\ip-\j)$);
\coordinate (T) at
($(C-\i-\jp)!\uu!(C-\ip-\jp)$);
\coordinate (F-\mm-\nn) at ($(B)!\vv!(T)$);
}
}
}
}
% Shade the one-layer oversampling region.
\foreach \i in {2,3,4}{
\pgfmathtruncatemacro{\ip}{\i+1}
\foreach \j in {2,3,4}{
\pgfmathtruncatemacro{\jp}{\j+1}
\fill[gray!35]
(C-\i-\j)--(C-\ip-\j)--(C-\ip-\jp)
--(C-\i-\jp)--cycle;
}
}
\fill[blue!35]
(C-3-3)--(C-4-3)--(C-4-4)--(C-3-4)--cycle;
% Draw the fine-grid edges.
\foreach \m in {0,...,20}{
\pgfmathtruncatemacro{\mp}{\m+1}
\foreach \n in {0,...,21}{
\draw[gray!65,line width=0.20pt]
(F-\m-\n)--(F-\mp-\n);
}
}
\foreach \m in {0,...,21}{
\foreach \n in {0,...,20}{
\pgfmathtruncatemacro{\np}{\n+1}
\draw[gray!65,line width=0.20pt]
(F-\m-\n)--(F-\m-\np);
}
}
% Draw the coarse-grid edges.
\foreach \i in {0,...,6}{
\pgfmathtruncatemacro{\ip}{\i+1}
\foreach \j in {0,...,6}{
\pgfmathtruncatemacro{\jp}{\j+1}
\draw[line width=0.75pt]
(C-\i-\j)--(C-\ip-\j)--(C-\ip-\jp)
--(C-\i-\jp)--cycle;
}
}
\draw[line width=1pt] (0,0) rectangle (7,7);
% Label the selected cell and the oversampling region.
\node at ($(C-3-3)!0.5!(C-4-4)$) {$K_i$};
\node at ($(C-2-4)!0.5!(C-3-5)$) {$K_i^1$};
\end{tikzpicture}
\caption{Nested coarse and fine quadrilateral meshes with a selected coarse element \(K_i\) and the corresponding one-layer oversampling region \(K_i^1\).}
\label{fig:grid_mh}
\end{figure}

Let \(\mathcal T_H=\{K_i\}_{i=1}^{N_c}\) be a conforming,
shape-regular, quasi-uniform coarse partition into quadrilaterals
for \(d=2\) or hexahedra for \(d=3\), and assume that
\(\mathcal T_h\) refines \(\mathcal T_H\). Write
\(H_K=\operatorname{diam}K\) and
\(H=\max_{K\in\mathcal T_H}H_K\). For each coarse block, define
the oversampling patches recursively by
\[
K_i^0=K_i,\qquad
K_i^{\ell+1}
=\bigcup\{K\in\mathcal T_H:
\overline K\cap\overline{K_i^\ell}\ne\varnothing\},
\qquad \ell\geq0.
\]
Each enlargement adds one layer of coarse blocks sharing a vertex
with the current patch; see Figure~\ref{fig:grid_mh}
for a two-dimensional illustration.

For a union \(D\) of fine cells, set
\(Q_h(D)=\{q|_D:q\in Q_h\}\). We identify each local pressure
function with its zero extension whenever it occurs in a global
expression. Such extensions belong to \(Q_h\) because the pressure
space is discontinuous.

\subsection{Spectral auxiliary space}

On each coarse block \(K_i\), let \(a_i^N\) denote the pressure
bilinear form obtained by eliminating the velocity from the local
mixed discretization with zero normal flux on \(\partial K_i\).
The local discretization uses the same quadrature as the global problem. 
Let \(\mathcal N_H\) denote the set of coarse-grid vertices,
including boundary vertices, and let
\(\{\chi_z\}_{z\in\mathcal N_H}\) be the associated continuous
mapped \(Q_1\) nodal basis functions.
For \(p,q\in Q_h(K_i)\), define
\[
 s_i(p,q)\coloneqq
 \int_{K_i}\widetilde\kappa\,pq\,\mathrm d\mathbf x,
\]
where
\[
 \widetilde\kappa\coloneqq
 \sum_{z\in\mathcal N_H}
 (\nabla\chi_z)^T\mathbb K\nabla\chi_z.
\]

The local spectral problem seeks
\((\lambda_j^i,\psi_j^i)\in\mathbb R\times Q_h(K_i)\), with
\(\psi_j^i\ne0\), such that
\[
 a_i^N(\psi_j^i,q)=\lambda_j^i s_i(\psi_j^i,q),
 \qquad\forall q\in Q_h(K_i).
\]
Order the eigenvalues as
\(0=\lambda_1^i\leq\lambda_2^i\leq\cdots,\)
and choose the eigenfunctions to be \(s_i\)-orthonormal.
Retaining the first \(J_i\) modes gives
\[
 Q_{\mathrm{aux}}(K_i)
 =\operatorname{span}\{\psi_j^i:1\leq j\leq J_i\}.
\]
We assume \(1\leq J_i<\dim Q_h(K_i)\), and set
\[
\Gamma\coloneqq\max_i\lambda_{J_i}^i,
\qquad \Lambda\coloneqq\min_i\lambda_{J_i+1}^i.
\]
The global auxiliary space and weighted inner product are
\[
 Q_{\mathrm{aux}}=\bigoplus_{i=1}^{N_c}Q_{\mathrm{aux}}(K_i),
 \qquad s(p,q)\coloneqq\sum_{i=1}^{N_c}s_i(p|_{K_i},q|_{K_i}).
\]
For a union \(D\) of coarse blocks, we also write
\(Q_{\mathrm{aux}}(D)=\bigoplus_{K_i\subset D}Q_{\mathrm{aux}}(K_i)\).
The \(s\)-orthogonal projection \(\pi:Q_h\to Q_{\mathrm{aux}}\) is
\[
 \pi q=\sum_{i=1}^{N_c}\sum_{j=1}^{J_i}s_i(q,\psi_j^i)\psi_j^i.
\]
We write \(\widetilde Q=\ker\pi\) and use the induced norms
\(\|q\|_a^2=a(q,q)\) and \(\|q\|_s^2=s(q,q)\).

\subsection{Ideal multiscale preconditioner}

To construct the ideal coarse space, introduce the augmented
bilinear form
\[
 g(p,q)\coloneqq a(p,q)+s(\pi p,\pi q),
 \qquad \|q\|_g^2=g(q,q).
\]
For each auxiliary eigenfunction \(\psi_j^i\), define the ideal
basis function \(\phi_j^i\in Q_h\) by
\begin{equation}
 g(\phi_j^i,q)=s(\psi_j^i,\pi q),
 \qquad\forall q\in Q_h.
 \label{eq:weak_glo_r}
\end{equation}
Equivalently, \(\phi_j^i\) minimizes
\(a(v,v)+s(\pi v-\psi_j^i,\pi v-\psi_j^i)\) over \(Q_h\).
The ideal coarse space is
\[
 Q_{\mathrm{glo}}
 =\operatorname{span}\{\phi_j^i:
 1\leq i\leq N_c,\ 1\leq j\leq J_i\}.
\]
As shown in Lemma~\ref{lemma:orthogonal_decomposition},
\(Q_h=Q_{\mathrm{glo}}\oplus_a\widetilde Q\).

For the variational construction below, we use
\(A,G:Q_h\to Q_h\) for the \(L^2\) operators induced by
\(a\) and \(g\), respectively:
\[
 (Av,q)=a(v,q),\qquad (Gv,q)=g(v,q),
 \qquad\forall v,q\in Q_h.
\]
For a discrete residual with \(L^2\) representative \(r\in Q_h\),
define the ideal coarse correction
\(A_0^{-1}:Q_h\to Q_{\mathrm{glo}}\) by
\[
a(A_0^{-1}r,q)=(r,q),
\qquad\forall q\in Q_{\mathrm{glo}}.
\]

For each coarse block \(K_i\), define the ideal corrector
\(A_i^{-1}:Q_h\to Q_h\) by
\[
 g(A_i^{-1}r,q)
 =\int_{K_i}rq\,\mathrm d\mathbf x,
 \qquad\forall q\in Q_h.
\]
Summing these equations over the coarse blocks gives \(G^{-1}=\sum_{i=1}^{N_c}A_i^{-1}.\)

The ideal multiscale preconditioner is defined by
\begin{equation}
 P^{-1}
 \coloneqq A_0^{-1}
 +(I-A_0^{-1}A)\,G^{-1}\,(I-AA_0^{-1}).
 \label{eq:ideal_preconditioner}
\end{equation}
Here \(I\) is the identity on \(Q_h\).
The right factor removes the residual component resolved by
the coarse solve, while the left factor projects the resulting
correction onto the \(a\)-orthogonal complement of
\(Q_{\mathrm{glo}}\).
The exactness property \(P^{-1}A=I\) is established in
Theorem~\ref{theorem:ideal_preconditioner_exactness}.

\subsection{Localized multiscale preconditioner}

Fix an oversampling parameter \(\ell\geq 1\).
For each auxiliary eigenfunction \(\psi_j^i\), define the localized
basis function \(\phi_{j,\mathrm{ms}}^i\in Q_h(K_i^\ell)\) by
\begin{equation}
 g(\phi_{j,\mathrm{ms}}^i,q)=s(\psi_j^i,\pi q),
 \qquad\forall q\in Q_h(K_i^\ell).
 \label{eq:weak_loc_r}
\end{equation}
The localized coarse space is
\[
 Q_{\mathrm{ms}}
 =\operatorname{span}\{\phi_{j,\mathrm{ms}}^i:
 1\leq i\leq N_c,\ 1\leq j\leq J_i\}.
\]
Define the localized coarse correction
\(A_{0,\mathrm{ms}}^{-1}:Q_h\to Q_{\mathrm{ms}}\) by
\[
a(A_{0,\mathrm{ms}}^{-1}r,q)=(r,q),
\qquad\forall q\in Q_{\mathrm{ms}}.
\]

For each coarse block \(K_i\), define the localized corrector
\(A_{i,\mathrm{ms}}^{-1}:Q_h\to Q_h(K_i^\ell)\) by
\[
g(A_{i,\mathrm{ms}}^{-1}r,q)
=\int_{K_i}rq\,\mathrm d\mathbf x,
\qquad\forall q\in Q_h(K_i^\ell).
\]
The assembled operator
\(C_{\mathrm{ms}}\coloneqq
\sum_{i=1}^{N_c}A_{i,\mathrm{ms}}^{-1}\)
is generally not \(L^2\)-symmetric.
We therefore use it to construct a symmetric localized
approximation \(G_{\mathrm{ms}}^{-1}:Q_h\to Q_h\) to \(G^{-1}\) by
\begin{equation}
 (G_{\mathrm{ms}}^{-1}r,q)
 =(C_{\mathrm{ms}}r,q)+(r,C_{\mathrm{ms}}q)
 -g(C_{\mathrm{ms}}r,C_{\mathrm{ms}}q),
 \qquad\forall q\in Q_h.
 \label{eq:localized_symmetric_correction}
\end{equation}

The localized multiscale preconditioner is defined by
\begin{equation}
 P_{\mathrm{ms}}^{-1}
 \coloneqq A_{0,\mathrm{ms}}^{-1}
 +(I-A_{0,\mathrm{ms}}^{-1}A)\,
 G_{\mathrm{ms}}^{-1}\,
 (I-AA_{0,\mathrm{ms}}^{-1}).
 \label{eq:localized_preconditioner}
\end{equation}
The spectral bounds for \(P_{\mathrm{ms}}^{-1}A\) are established
in Theorem~\ref{theorem:multiscale_preconditioner_spectral_equivalence}.

If \(\ell\) is large enough that \(K_i^\ell=\Omega\) for all
\(i\), the localized basis functions and correctors coincide
with their ideal counterparts. In particular,
\[
 Q_{\mathrm{ms}}=Q_{\mathrm{glo}},\qquad
 A_{0,\mathrm{ms}}^{-1}=A_0^{-1},\qquad
 C_{\mathrm{ms}}=G^{-1}.
\]
Substituting \(C_{\mathrm{ms}}=G^{-1}\) into
\eqref{eq:localized_symmetric_correction} gives
\(G_{\mathrm{ms}}^{-1}=G^{-1}\), and consequently
\(P_{\mathrm{ms}}^{-1}=P^{-1}\).

\section{Analysis} \label{sec:analysis}

We establish the exactness of the ideal preconditioner. For the localized multiscale preconditioner, localization error estimates for the coarse basis functions and correctors yield spectral bounds for the preconditioned operator.

Throughout the localization analysis, we assume that the permeability
tensor \(\mathbb K\) is constant on each fine cell \(\tau\), with value
\(\mathbb K_\tau\). We denote the uniform lower and upper spectral
bounds of \(\mathbb K\) over \(\Omega\) by
\[
 \mathbb{K}_{\min}\coloneqq\operatorname*{ess\,inf}_{x\in\Omega}
 \lambda_{\min}\bigl(\mathbb K(x)\bigr),\qquad
 \mathbb{K}_{\max}\coloneqq\operatorname*{ess\,sup}_{x\in\Omega}
 \lambda_{\max}\bigl(\mathbb K(x)\bigr).
\]

Let \(F_\tau:(0,1)^d\to\tau\) be the bilinear or trilinear element map and
\(h_\tau=\operatorname{diam}\tau\). We assume
\begin{equation}
 \|DF_\tau\|_{L^\infty}\lesssim h_\tau,\qquad
 \|D(F_\tau^{-1})\|_{L^\infty}\lesssim h_\tau^{-1},\qquad
 \det DF_\tau\simeq h_\tau^d,
 \label{eq:isoparametric_shape_regularity}
\end{equation}
with analogous bounds for the coarse maps \(F_K\).
The notation \(X\lesssim Y\) means \(X\leq CY\) for some
positive constant \(C\), and \(X\simeq Y\) denotes two-sided bounds.
For symmetric matrices \(A\) and \(B\), we write
\(A\succeq B\) if \(A-B\) is positive semidefinite.

\subsection{Exactness of the ideal preconditioner}

The ideal construction relies on the energy-orthogonal decomposition
induced by the auxiliary projection.

\begin{lemma}
\label{lemma:orthogonal_decomposition}
The global relaxed basis functions are linearly independent, and
the associated coarse space satisfies
\[
 Q_h=Q_{\mathrm{glo}}\oplus_a\widetilde Q,
\]
where \(\widetilde Q=\ker\pi\) and \(\oplus_a\) denotes an
\(a\)-orthogonal direct sum.
\end{lemma}
\begin{proof}
Suppose that \(\sum_{i,j}c_j^i\phi_j^i=0\), and set
\(\psi=\sum_{i,j}c_j^i\psi_j^i\). By \eqref{eq:weak_glo_r},
\[
 s(\psi,\pi q)=0,\qquad\forall q\in Q_h.
\]
Taking \(q=\psi\) gives \(\|\psi\|_s^2=0\). The orthonormality
of the auxiliary basis then implies \(c_j^i=0\) for all \(i,j\),
so the global basis is linearly independent and
\(\dim Q_{\mathrm{glo}}=\dim Q_{\mathrm{aux}}\).

For \(z\in\widetilde Q\), the same variational equation gives
\[
 a(\phi_j^i,z)=g(\phi_j^i,z)=s(\psi_j^i,\pi z)=0.
\]
Thus \(Q_{\mathrm{glo}}\perp_a\widetilde Q\). Since \(\pi\) is
onto \(Q_{\mathrm{aux}}\), rank--nullity yields
\(\dim\widetilde Q=\dim Q_h-\dim Q_{\mathrm{aux}}\), completing
the decomposition.
\end{proof}

The following projection properties connect this decomposition
with the Galerkin coarse correction operators.

\begin{lemma}
\label{lemma:coarse_space_projections}
The operators \(A_0^{-1}A\) and \(A_{0,\mathrm{ms}}^{-1}A\)
are the \(a\)-orthogonal projections onto \(Q_{\mathrm{glo}}\)
and \(Q_{\mathrm{ms}}\), respectively.
In particular,
\[
 (A_0^{-1}A)^2=A_0^{-1}A,\qquad
 (I-A_0^{-1}A)^2=I-A_0^{-1}A.
\]
The same identities hold with \(A_0^{-1}\) replaced by
\(A_{0,\mathrm{ms}}^{-1}\).
Moreover,
\[
 \operatorname{range}(A_0^{-1}A)=Q_{\mathrm{glo}},\qquad
 \ker(A_0^{-1}A)=\widetilde Q.
\]
\end{lemma}
\begin{proof}
Let \(R\) be either \(R_0\) or, under the stated independence
condition, \(R_{0,\mathrm{ms}}\). Since \(A\) is positive definite
and \(R\) has full row rank, \(RAR^T\) is positive definite.
The operator \(\mathcal P=R^T(RAR^T)^{-1}RA\) satisfies
\[
 \operatorname{range}(\mathcal P)\subseteq\operatorname{range}(R^T),
 \qquad \mathcal PR^T=R^T.
\]
Moreover, for every \(v=R^Tc\),
\[
 a(q-\mathcal Pq,v)
 =c^T\bigl[RA-RAR^T(RAR^T)^{-1}RA\bigr]q=0.
\]
Hence \(\mathcal P\) is the \(a\)-orthogonal projection onto
\(\operatorname{range}(R^T)\), and both \(\mathcal P\) and
\(I-\mathcal P\) are idempotent. The kernel identity follows from
Lemma~\ref{lemma:orthogonal_decomposition}.
\end{proof}

The auxiliary term in \(g\) vanishes whenever one argument belongs
to \(\widetilde Q\).
The ideal corrector therefore recovers the component left by the
coarse projection.

\begin{theorem}
\label{theorem:ideal_preconditioner_exactness}
The ideal preconditioner \eqref{eq:ideal_preconditioner}
satisfies \(P^{-1}A=I\).
\end{theorem}
\begin{proof}
For \(q\in Q_h\), Lemmas~\ref{lemma:orthogonal_decomposition}
and~\ref{lemma:coarse_space_projections} give
\[
 q=q_0+q_\perp,\qquad
 q_0=A_0^{-1}Aq\in Q_{\mathrm{glo}},\qquad
 q_\perp=(I-A_0^{-1}A)q\in\widetilde Q.
\]
Since \(\pi q_\perp=0\),
\(g(q_\perp,v)=a(q_\perp,v)\) for every \(v\in Q_h\).
We have
\begin{equation}
 Gq_\perp=Aq_\perp.
 \label{eq:ideal_corrector_identity_on_kernel}
\end{equation}
Using \((I-AA_0^{-1})A=A(I-A_0^{-1}A)\) and the projection
identity \((I-A_0^{-1}A)q_\perp=q_\perp\), we obtain
\[
 \begin{aligned}
 P^{-1}Aq
 &=q_0+(I-A_0^{-1}A) G^{-1}Aq_\perp\\
 &=q_0+q_\perp=q.
 \end{aligned}
\]
The conclusion follows from the invertibility of \(A\).
\end{proof}

\subsection{Discrete localization estimates}
We establish the spectral, cutoff, and lifting estimates used in the
localization analysis.

\begin{lemma}
\label{lemma:spectral_estimate_kernel}
For any \(q\in Q_h\), let \(q_i=q|_{K_i}\). Then
\[
s_i((I-\pi)q,(I-\pi)q)
\leq \Lambda^{-1}a_i^N(q_i,q_i),
\qquad i=1,\ldots,N_c.
\]
Moreover, \(s(q,q)\leq\Lambda^{-1}a(q,q)\)
for all \(q\in\widetilde Q\).
\end{lemma}

\begin{proof}
Expand \(q_i=\sum_jc_j^i\psi_j^i\) in the local
\(s_i\)-orthonormal eigenbasis.
Since \(\pi\) retains the first \(J_i\) modes,
\[
 s_i((I-\pi)q,(I-\pi)q)
 =\sum_{j>J_i}(c_j^i)^2
 \leq\Lambda^{-1}\sum_j\lambda_j^i(c_j^i)^2
 =\Lambda^{-1}a_i^N(q_i,q_i).
\]

Completing the square gives
\[
a(q,q)=\max_{\mathbf y}
\bigl\{2q^TB\mathbf y-\mathbf y^TM\mathbf y\bigr\},
\]
and the same characterization holds for each local Neumann form.
For each coarse block \(K_i\), set \(\mathbf y_i=(M_i^N)^{-1}(B_i^N)^Tq_i\). Let \(\mathbf y\) be the sum of their zero extensions. By elementwise assembly,
\[
\begin{aligned}
\sum_i a_i^N(q_i,q_i)
&=\sum_i\bigl(
2q_i^TB_i^N\mathbf y_i
-\mathbf y_i^TM_i^N\mathbf y_i
\bigr)\\
&=2q^TB\mathbf y-\mathbf y^TM\mathbf y
\leq a(q,q).
\end{aligned}
\]
For \(q\in\ker\pi\), summing the local spectral estimates yields
the global bound.
\end{proof}

Let \(\mathcal N_h\) denote the set of fine-grid vertices.
For each \(z\in\mathcal N_h\), let \(M_z\) and \(B_z\) be the
corresponding vertex blocks, and let \(\operatorname{st}_h(z)\)
be the union of fine cells whose closures contain \(z\).
The Schur energy admits the decomposition
\begin{equation}
 a(p,q)=\sum_{z\in\mathcal N_h}a_z(p,q),\qquad
 a_z(p,q)=(B_z^Tq)^TM_z^{-1}(B_z^Tp).
 \label{eq:vertex_schur_decomposition}
\end{equation}

Assign each fine vertex to one coarse block whose closure
contains it, and denote the vertices assigned to \(K\)
by \(\mathcal N_h(K)\).
For \(K=K_i\), write \(s_K=s_i\) and define
\begin{equation}
 a_K(p,q)=\sum_{z\in\mathcal N_h(K)}a_z(p,q),\qquad
 g_K(p,q)=a_K(p,q)+s_K(\pi p,\pi q).
 \label{eq:local_g_form}
\end{equation}
Thus \(g=\sum_Kg_K\).
Note that \(a_K\) generally differs from \(a_i^N\)
for \(K=K_i\).
The form \(g_K\) depends only on the degrees of freedom
in the one-layer patch of \(K\).

The vertex Schur forms satisfy the following local estimate.

\begin{lemma}
\label{lemma:local_vertex_scaling}
For every \(q\in Q_h\) and \(z\in\mathcal N_h\),
\begin{equation}
 a_z(q,q)\lesssim
 \sum_{\tau\subset\operatorname{st}_h(z)}
 H_{K(\tau)}^2 h_\tau^{-2} \int_{\tau} \tilde{\kappa} q^2.
 \label{eq:vertex_schur_scaling}
\end{equation}
\end{lemma}

\begin{proof}
Fix \(z\in\mathcal N_h\).
For \(\tau\subset\operatorname{st}_h(z)\), set \(K=K(\tau)\).
Let \(X_\nu\), \(\nu\in\mathcal N_H(K)\), be the vertices of
\(K\), and fix one vertex \(X_{\nu_0}\).
Affine reproduction gives
\[
 \xi=
 \sum_{\nu\in\mathcal N_H(K)}
 \bigl[\xi\cdot(X_\nu-X_{\nu_0})\bigr]\nabla\chi_\nu(x),
 \qquad \xi\in\mathbb R^d.
\]
Since \(|X_\nu-X_{\nu_0}|\leq H_K\), Cauchy--Schwarz in the
\(\mathbb K_\tau\)-inner product yields
\[
 \xi^T\mathbb K_\tau\xi
 \lesssim H_K^2|\xi|^2\widetilde\kappa(x),
 \qquad x\in\tau.
\]
Taking the maximum over \(|\xi|=1\) and integrating over
\(\tau\), we obtain
\begin{equation}
 |\tau|\lambda_{\max}(\mathbb K_\tau)
 \lesssim H_K^2 \int_\tau\widetilde\kappa d\mathbf x.
 \label{eq:cell_weight_lower_bound}
\end{equation}

Let \(\mathbf b_{\tau z}^T\) be the row of \(B_z\) associated
with \(\tau\), and let \(M_{z,\tau}(\mathbb K_\tau)\) denote
the corresponding element contribution to \(M_z\).
The local inverse estimate, vertex quadrature, and
\(\mathbb K_\tau^{-1}\succeq
\lambda_{\max}(\mathbb K_\tau)^{-1}I\) give
\begin{equation}
 \begin{aligned}
 |\mathbf b_{\tau z}^T\mathbf c_z|^2
 &\lesssim
 |\tau|h_\tau^{-2}\lambda_{\max}(\mathbb K_\tau)
 \mathbf c_z^TM_{z,\tau}(\mathbb K_\tau)\mathbf c_z
 \\
 &\lesssim
 H_{K(\tau)}^2 h_\tau^{-2}
 \mathbf c_z^TM_{z,\tau}(\mathbb K_\tau)\mathbf c_z \int_\tau\widetilde\kappa d\mathbf x,
 \end{aligned}
 \label{eq:btauz_cz_estimate}
\end{equation}
where the second inequality follows from
\eqref{eq:cell_weight_lower_bound}.

Finally, using
\(M_z=\sum_{\tau\subset\operatorname{st}_h(z)}
M_{z,\tau}(\mathbb K_\tau)\)
and applying Cauchy--Schwarz over the fine cells yields
\[
 a_z(q,q)
 =\sup_{\mathbf c_z\ne0}
 \frac{|q^TB_z\mathbf c_z|^2}
      {\mathbf c_z^TM_z\mathbf c_z}
 \lesssim
 \sum_{\tau\subset\operatorname{st}_h(z)}
 H_{K(\tau)}^2 h_\tau^{-2}
 (q|_\tau)^2 \int_\tau\widetilde\kappa d\mathbf x.
\]
This completes the proof.
\end{proof}

For $\ell\geq 1$, let $\widehat\eta_i^\ell$ be the continuous
mapped $Q_1$ function whose values at all coarse-grid vertices,
including boundary vertices, are prescribed by
\[
\widehat\eta_i^\ell(z)=1 \quad \text{if } z\in\overline{K_i^{\ell-1}},
\qquad \widehat\eta_i^\ell(z)=0 \quad \text{otherwise}.
\]
Since the nodal values of $\widehat\eta_i^\ell$ belong to
$\{0,1\}$, the Cauchy--Schwarz inequality and the uniformly
bounded number of local nodal basis functions yield
\[
(\nabla\widehat\eta_i^\ell)^T\mathbb K
\nabla\widehat\eta_i^\ell
\lesssim\widetilde\kappa
\]
on each coarse block.
Define the discrete cutoff by its fine-cell averages:
\begin{equation}
 \eta_i^\ell|_\tau
 =\frac{1}{|\tau|}
 \int_\tau\widehat\eta_i^\ell\,\mathrm d\mathbf x,
 \qquad \tau\in\mathcal T_h.
 \label{eq:discrete_cutoff}
\end{equation}
Then \(\eta_i^\ell\in Q_h\) and
\begin{equation}
 0\leq\eta_i^\ell\leq1\ \text{in }\Omega,
 \qquad
 \eta_i^\ell=1\ \text{in }K_i^{\ell-1},
 \qquad
 \eta_i^\ell=0\ \text{in }\Omega\setminus K_i^\ell.
 \label{eq:discrete_cutoff_properties}
\end{equation}
For every fine cell \(\tau\subset K\) and every vertex \(z\)
of \(\tau\), cell averaging and the map give
\begin{equation}
 \bigl|\left.\eta_i^\ell\right|_\tau
       -\widehat\eta_i^\ell(z)\bigr|
 \lesssim h_\tau
 \|\nabla\widehat\eta_i^\ell\|_{L^\infty(\tau)}
 \lesssim \frac{h_\tau}{H_K}.
 \label{eq:cutoff_cell_average_difference}
\end{equation}

The following lemma provides the cutoff stability in the augmented
energy needed to estimate truncation errors for the global basis
functions and correctors.

\begin{lemma}
\label{lemma:discrete_cutoff_stability}
For every integer \(\ell\geq2\) and every \(q\in Q_h\),
\begin{equation}
 \sum_{K\subset K_i^{\ell+1}\setminus K_i^{\ell-2}}
 g_K((1-\eta_i^\ell)q,(1-\eta_i^\ell)q)
 \lesssim
 (1+\Lambda^{-1})
 \sum_{K\subset K_i^{\ell+1}\setminus K_i^{\ell-2}}
 g_K(q,q).
 \label{eq:discrete_cutoff_stability}
\end{equation}
\end{lemma}

\begin{proof}
Set \(v=(1-\eta_i^\ell)q\).
For each fine vertex \(z\), define
\(r_z=(\widehat\eta_i^\ell(z)-\eta_i^\ell)q\)
on \(\operatorname{st}_h(z)\), with zero extension elsewhere.
Then
\[
 B_z^Tv
 =(1-\widehat\eta_i^\ell(z))B_z^Tq+B_z^Tr_z,
\]
where the second term involves only fine cells in
\(K_i^\ell\setminus K_i^{\ell-1}\).
Since \(0\leq\widehat\eta_i^\ell(z)\leq1\),
\[
 a_z(v,v)\leq2a_z(q,q)+2a_z(r_z,r_z).
\]

For \(\tau\subset K\cap\operatorname{st}_h(z)\),
\eqref{eq:cutoff_cell_average_difference} gives
\[
 (r_z|_\tau)^2
 =\bigl(\widehat\eta_i^\ell(z)-\eta_i^\ell|_\tau\bigr)^2
 (q|_\tau)^2
 \lesssim\frac{h_\tau^2}{H_K^2}(q|_\tau)^2.
\]

Applying Lemma~\ref{lemma:local_vertex_scaling} and
\eqref{eq:cutoff_cell_average_difference}, we obtain
\[
a_z(r_z,r_z)
\lesssim
\sum_{\substack{\tau\subset\operatorname{st}_h(z)\\
\tau\subset K_i^\ell\setminus K_i^{\ell-1}}}
H_{K(\tau)}^2 h_\tau^{-2}
\int_\tau \widetilde\kappa\,r_z^2\,\mathrm d\mathbf x\\
\lesssim
\sum_{K\subset K_i^\ell\setminus K_i^{\ell-1}}
\int_{K\cap\operatorname{st}_h(z)}
\widetilde\kappa\,q^2\,\mathrm d\mathbf x.
\]

Each fine cell belongs to only a uniformly bounded number of
vertex stars. Summing the vertex estimates over the vertices
assigned to \(K_i^{\ell+1}\setminus K_i^{\ell-2}\) therefore yields
\begin{equation}
 \sum_{K\subset K_i^{\ell+1}\setminus K_i^{\ell-2}}a_K(v,v)
 \lesssim
 \sum_{K\subset K_i^{\ell+1}\setminus K_i^{\ell-2}}a_K(q,q)
 +\sum_{K\subset K_i^\ell\setminus K_i^{\ell-1}}s_K(q,q).
 \label{eq:schur_cutoff_product}
\end{equation}

We next estimate the projection contribution.
Outside \(K_i^\ell\setminus K_i^{\ell-1}\), the function \(v\)
equals either zero or \(q\). Since \(\pi\) acts independently
on each coarse block,
\[
 s_K(\pi v,\pi v)\leq s_K(\pi q,\pi q).
\]
On the transition blocks \(K\subset K_i^\ell\setminus K_i^{\ell-1}\),
contractivity and orthogonality give
\[
 s_K(\pi v,\pi v)
 \leq s_K(v,v)
 \leq s_K(q,q)
 =s_K(\pi q,\pi q)+s_K((I-\pi)q,(I-\pi)q).
\]
Summing these estimates yields
\[
 \begin{aligned}
 \sum_{K\subset K_i^{\ell+1}\setminus K_i^{\ell-2}}
 s_K(\pi v,\pi v)
 &\leq
 \sum_{K\subset K_i^{\ell+1}\setminus K_i^{\ell-2}}
 s_K(\pi q,\pi q)\\
 &\quad+
 \sum_{K\subset K_i^\ell\setminus K_i^{\ell-1}}
 s_K((I-\pi)q,(I-\pi)q).
 \end{aligned}
\]

Applying Lemma~\ref{lemma:spectral_estimate_kernel}
and then the vertex-block Neumann comparison gives
\[
\sum_{K\subset K_i^\ell\setminus K_i^{\ell-1}}
 s_K((I-\pi)q,(I-\pi)q)
 \leq\Lambda^{-1}
 \sum_{K\subset K_i^{\ell+1}\setminus K_i^{\ell-2}}
 a_K(q,q).
\]
The same orthogonal decomposition also gives
\[
\sum_{K\subset K_i^\ell\setminus K_i^{\ell-1}}s_K(q,q)
 \leq
 \sum_{K\subset K_i^\ell\setminus K_i^{\ell-1}}
 s_K(\pi q,\pi q)
 +\Lambda^{-1}
 \sum_{K\subset K_i^{\ell+1}\setminus K_i^{\ell-2}}
 a_K(q,q).
\]
Combining the preceding estimates completes the proof.
\end{proof}

To construct a local right inverse of \(\pi\), define the mapped
bubble and its fine-cell averages by
\begin{equation}
 \widehat b_K(F_K(\widehat{\mathbf x}))
 =\prod_{r=1}^d4\widehat x_r(1-\widehat x_r),\qquad
 b_K|_\tau
 =\frac{1}{|\tau|}\int_\tau\widehat b_K\,\mathrm d\mathbf x.
 \label{eq:coarse_bubble}
\end{equation}
Both functions are extended by zero outside \(K\).
Set
\[
 C_\pi\coloneqq
 \max_i\sup_{0\ne\mu\in Q_{\mathrm{aux}}(K_i)}
 \frac{s_i(\mu,\mu)}{s_i(b_{K_i}\mu,\mu)}.
\]
Since \(b_K\) is positive on every fine cell in \(K\),
\(C_\pi\) is finite on any fixed mesh.

The following lemma constructs a lifting that preserves the
coarse-block support and controls its energy.

\begin{lemma}
\label{lemma:exterior_auxiliary_lifting}
For every union \(D\) of coarse blocks and every
\(w\in Q_{\mathrm{aux}}(D)\), there exists \(v\in Q_h(D)\) such that
\begin{equation}
 \pi v=w,\qquad
 a(v,v)\lesssim C_\pi^2(1+\Gamma)s(w,w).
 \label{eq:exterior_lifting_estimate}
\end{equation}
\end{lemma}

\begin{proof}
Since $\pi$ acts blockwise, we seek a lifting of the form
\[
 v=\sum_{K\subset D}b_K\mu_K,
 \qquad \mu_K\in Q_{\mathrm{aux}}(K).
\]
To enforce \(\pi v=w\), choose \(\mu_K\) from the local
moment system
\begin{equation}
 s_K(b_K\mu_K,\nu)=s_K(w,\nu),
 \qquad \nu\in Q_{\mathrm{aux}}(K).
 \label{eq:bubble_moment_correction}
\end{equation}
Positivity of \(b_K\) makes this system positive definite.
The moment conditions then imply
\(v\in Q_h(D)\) and \(\pi v=w\).

Taking \(\nu=\mu_K\) in
\eqref{eq:bubble_moment_correction} and using the definition
of \(C_\pi\), we obtain
\[
 \|\mu_K\|_{s_K}^2
 \leq C_\pi s_K(w,\mu_K)
 \leq C_\pi\|w\|_{s_K}\|\mu_K\|_{s_K}.
\]
Consequently,
\[
 \|\mu_K\|_{s_K}\leq C_\pi\|w\|_{s_K}.
\]

It remains to estimate the energy of \(v\).
We first control each contribution \(b_K\mu_K\).
For \(K=K_i\), the bubble satisfies
\[
 \widehat b_K=0\quad\text{on }\partial K,
 \qquad
 \bigl|b_K|_\tau-\widehat b_K(z)\bigr|
 \lesssim\frac{h_\tau}{H_K},
\]
where $\tau\subset K$ and $z$ is a vertex of $\tau$.
Using a vertex product decomposition similar to that
in the proof of Lemma~\ref{lemma:discrete_cutoff_stability},
together with Lemma~\ref{lemma:local_vertex_scaling},
we obtain
\[
\begin{aligned}
a(b_K\mu_K,b_K\mu_K)
 \lesssim a_i^N(\mu_K,\mu_K)+s_K(\mu_K,\mu_K)\\
 \leq(1+\Gamma)s_K(\mu_K,\mu_K).
\end{aligned}
\]

Cauchy--Schwarz in the vertex forms and bounded overlap give
\[
 a(v,v)
 \lesssim\sum_{K\subset D}a(b_K\mu_K,b_K\mu_K)
 \lesssim(1+\Gamma)\sum_{K\subset D}\|\mu_K\|_{s_K}^2
 \leq C_\pi^2(1+\Gamma)s(w,w).
\]
This completes the proof.
\end{proof}

\subsection{Coarse-space localization}

We first estimate the localization error for basis functions
associated with a single coarse block.
The resulting blockwise estimate will then be used to control
the coarse-space perturbation.

\begin{lemma}
\label{lemma:relaxed_basis_localization}
For \(\ell\geq2\), the ideal and localized multiscale basis
functions defined by \eqref{eq:weak_glo_r} and
\eqref{eq:weak_loc_r}, respectively, satisfy
\begin{equation}
 \|\phi_j^i-\phi_{j,\mathrm{ms}}^i\|_g^2
 \lesssim
 C_\pi^2(1+\Gamma)(1+\Lambda^{-1})
 \theta^{\lfloor(\ell-2)/3\rfloor}
 \|\phi_j^i\|_a^2,
 \label{eq:relaxed_basis_localization}
\end{equation}
where
\begin{equation}
 \theta\coloneqq
 \left(1+\frac{1}{C_0\sqrt{1+\Lambda^{-1}}}\right)^{-1}
 \in(0,1),
 \label{eq:relaxed_basis_decay_factor}
\end{equation}
and \(C_0\geq1\) is a fixed constant implicit in
Lemma~\ref{lemma:discrete_cutoff_stability}.
The estimate also holds for arbitrary linear combinations
\(\sum_{k=1}^{J_i}c_k\phi_k^i\) and
\(\sum_{k=1}^{J_i}c_k\phi_{k,\mathrm{ms}}^i\)
associated with the same coarse block \(K_i\).
\end{lemma}
\begin{proof}
Galerkin orthogonality gives
\[
 g(\phi_j^i-\phi_{j,\mathrm{ms}}^i,q)=0,
 \qquad q\in Q_h(K_i^\ell).
\]
Since \(\eta_i^\ell\phi_j^i\in Q_h(K_i^\ell)\), the
best-approximation property yields
\begin{equation}
 \|\phi_j^i-\phi_{j,\mathrm{ms}}^i\|_g^2
 \leq\|(1-\eta_i^\ell)\phi_j^i\|_g^2.
\label{eq:phiji_phijmsi_1etaphiji}
\end{equation}
By Lemma~\ref{lemma:discrete_cutoff_stability} and the locality
of \(g_K\),
\begin{equation}
 \begin{aligned}
 \|(1-\eta_i^\ell)\phi_j^i\|_g^2
 &\lesssim
 \sum_{K\subset\Omega\setminus K_i^{\ell+1}}
 g_K(\phi_j^i,\phi_j^i) +
 (1+\Lambda^{-1})
 \sum_{K\subset K_i^{\ell+1}\setminus K_i^{\ell-2}}
 g_K(\phi_j^i,\phi_j^i)\\
 &\leq
 (1+\Lambda^{-1})
 \sum_{K\subset\Omega\setminus K_i^{\ell-2}}
 g_K(\phi_j^i,\phi_j^i).
 \end{aligned}
 \label{eq:relaxed_basis_truncation}
\end{equation}

Since \(\psi_j^i\) is supported in \(K_i\),
\eqref{eq:weak_glo_r} gives
\[
 g(\phi_j^i,q)=0
 \qquad\text{whenever }q|_{K_i}=0.
\]
Taking \(q=(1-\eta_i^\ell)\phi_j^i\) and splitting the sum
over coarse blocks, we obtain
\[
 \sum_{K\subset\Omega\setminus K_i^{\ell+1}}
 g_K(\phi_j^i,\phi_j^i)
 +
 \sum_{K\subset K_i^{\ell+1}\setminus K_i^{\ell-2}}
 g_K(\phi_j^i,(1-\eta_i^\ell)\phi_j^i)
 =0.
\]
The Cauchy--Schwarz inequality and
Lemma~\ref{lemma:discrete_cutoff_stability} then give
\[
 \sum_{K\subset\Omega\setminus K_i^{\ell+1}}
 g_K(\phi_j^i,\phi_j^i)
 \leq
 C_0\sqrt{1+\Lambda^{-1}}
 \sum_{K\subset K_i^{\ell+1}\setminus K_i^{\ell-2}}
 g_K(\phi_j^i,\phi_j^i).
\]

Writing the ring energy as a difference of exterior energies
and rearranging gives
\[
 \sum_{K\subset\Omega\setminus K_i^{\ell+1}}
 g_K(\phi_j^i,\phi_j^i)
 \leq
 \theta
 \sum_{K\subset\Omega\setminus K_i^{\ell-2}}
 g_K(\phi_j^i,\phi_j^i).
\]
Iterating this estimate over successive three-layer intervals,
we obtain
\begin{equation}
 \sum_{K\subset\Omega\setminus K_i^{\ell-2}}
 g_K(\phi_j^i,\phi_j^i)
 \leq
 \theta^{\lfloor(\ell-2)/3\rfloor}
 \sum_{K\subset\Omega\setminus K_i}
 g_K(\phi_j^i,\phi_j^i).
 \label{eq:relaxed_basis_tail_decay}
\end{equation}

To control the initial exterior energy, apply
Lemma~\ref{lemma:exterior_auxiliary_lifting}.
It provides \(v\in Q_h(\Omega\setminus K_i)\) with
\(\pi v=(\pi\phi_j^i)|_{\Omega\setminus K_i}\) and
\[
 \|v\|_a^2
 \lesssim C_\pi^2(1+\Gamma)
 \sum_{K\subset\Omega\setminus K_i}
 s_K(\pi\phi_j^i,\pi\phi_j^i).
\]
Exterior harmonicity and the Cauchy--Schwarz inequality give
\[
 \sum_{K\subset\Omega\setminus K_i}
 s_K(\pi\phi_j^i,\pi\phi_j^i)
 =-a(\phi_j^i,v)
 \lesssim
 C_\pi\sqrt{1+\Gamma}\,\|\phi_j^i\|_a
 \left(
 \sum_{K\subset\Omega\setminus K_i}
 s_K(\pi\phi_j^i,\pi\phi_j^i)
 \right)^{1/2}.
\]
Consequently,
\[
 \sum_{K\subset\Omega\setminus K_i}
 s_K(\pi\phi_j^i,\pi\phi_j^i)
 \lesssim C_\pi^2(1+\Gamma)\|\phi_j^i\|_a^2.
\]
Using \(a=\sum_Ka_K\) and \(C_\pi\geq1\), we conclude that
\[
 \sum_{K\subset\Omega\setminus K_i}
 g_K(\phi_j^i,\phi_j^i)
 \lesssim C_\pi^2(1+\Gamma)\|\phi_j^i\|_a^2.
\]
Combining this bound with \eqref{eq:relaxed_basis_tail_decay},
\eqref{eq:relaxed_basis_truncation}, and \eqref{eq:phiji_phijmsi_1etaphiji} proves \eqref{eq:relaxed_basis_localization}.

For a fixed coarse block \(K_i\), any combination
\(\sum_{k=1}^{J_i}c_k\psi_k^i\) remains supported in \(K_i\).
The same argument, together with linearity, yields the stated
estimate for the corresponding combinations of ideal and
localized basis functions.
\end{proof}

We next combine the blockwise localization estimates. 

\begin{lemma}
\label{lemma:collective_offline_localization}
For \(\ell\geq2\) and arbitrary coefficients \(\{c_j^i\}\), let
\[
 v_0=\sum_{i=1}^{N_c}\sum_{j=1}^{J_i}c_j^i\phi_j^i,
 \qquad
 v_{\mathrm{ms}}
 =\sum_{i=1}^{N_c}\sum_{j=1}^{J_i}
 c_j^i\phi_{j,\mathrm{ms}}^i.
\]
There exists a constant \(C>0\), independent of \(\ell\)
and the coefficients \(\{c_j^i\}\), such that
\begin{equation}
 \|v_0-v_{\mathrm{ms}}\|_a
 \leq\eta_{\mathrm{off}}\|v_0\|_a,
 \label{eq:collective_offline_localization}
\end{equation}
where
\[
 \eta_{\mathrm{off}}^2
 \coloneqq 
 C(\ell+1)^d C_\pi^2(1+\Gamma)(1+\Lambda^{-1})^2
 \left(C_\pi^2(1+\Gamma)
       +H^{-2}\frac{\mathbb{K}_{\max}}{\mathbb{K}_{\min}}\right)
 \theta^{\lfloor(\ell-2)/3\rfloor}.
\]
Here \(\theta\) is defined by
\eqref{eq:relaxed_basis_decay_factor}.
\end{lemma}

\begin{proof}
For each coarse block \(K_i\), set
\[
 v_i=\sum_{j=1}^{J_i}c_j^i\phi_j^i,
 \qquad
 e_i=\sum_{j=1}^{J_i}c_j^i
       (\phi_j^i-\phi_{j,\mathrm{ms}}^i),
\]
and let \(e=\sum_i e_i=v_0-v_{\mathrm{ms}}\).
The auxiliary functions associated with \(v_i\) are supported
in \(K_i\), while \(v_i-e_i\) is supported in \(K_i^\ell\).
The locality of \(g\) therefore gives
\[
 g(e_i,q)=0
 \qquad\text{whenever }q|_{K_i^{\ell+1}}=0.
\]
Taking \(q=(1-\eta_i^{\ell+2})e\) and applying
the Cauchy--Schwarz inequality, we obtain
\[
\|e\|_g^2
 =\sum_i g(e_i,\eta_i^{\ell+2}e)
 \leq
 \left(\sum_i\|e_i\|_g^2\right)^{1/2}
 \left(\sum_i\|\eta_i^{\ell+2}e\|_g^2\right)^{1/2}.
\]

To estimate the second factor, write
\(\eta_i^{\ell+2}e=e-(1-\eta_i^{\ell+2})e\).
Applying Lemma~\ref{lemma:discrete_cutoff_stability} on
\(K_i^{\ell+3}\setminus K_i^\ell\) and using the locality
of \(g_K\) gives
\[
 \|\eta_i^{\ell+2}e\|_g^2
 \lesssim
 (1+\Lambda^{-1})
 \sum_{K\subset K_i^{\ell+3}}g_K(e,e).
\]
Summing over the coarse blocks yields,
\[
 \sum_i\|\eta_i^{\ell+2}e\|_g^2
 \lesssim
 (1+\Lambda^{-1})(\ell+1)^d\|e\|_g^2.
\]
Combining these bounds and applying
Lemma~\ref{lemma:relaxed_basis_localization} to each coarse
block, we obtain
\begin{equation}
 \|e\|_g^2
 \lesssim
 C_\pi^2(1+\Gamma)(1+\Lambda^{-1})^2(\ell+1)^d
 \theta^{\lfloor(\ell-2)/3\rfloor}
 \sum_i\|v_i\|_a^2.
 \label{eq:collective_error_block_sum}
\end{equation}

We next bound the block contributions in terms of \(v_0\).
Let \(\psi^i=\sum_jc_j^i\psi_j^i\).
Testing the variational equation for \(v_i\) with \(v_i\)
and completing the square gives
\[
 \|v_i\|_a^2
 =\tfrac14\|\psi^i\|_s^2
  -\|\pi v_i-\tfrac12\psi^i\|_s^2
 \leq\tfrac14\|\psi^i\|_s^2.
\]
Set \(\psi=\sum_i\psi^i\) and
\(\mu=\psi-\pi v_0\in Q_{\mathrm{aux}}\).
Summing the global basis equations yields
\[
 a(v_0,q)=s(\mu,\pi q),
 \qquad q\in Q_h.
\]
By Lemma~\ref{lemma:exterior_auxiliary_lifting}
with $D=\Omega$, there exists $q_\mu\in Q_h$ such that
\[
 \pi q_\mu=\mu,
 \qquad
 \|q_\mu\|_a^2
 \lesssim C_\pi^2(1+\Gamma)\|\mu\|_s^2.
\]
Consequently,
\[
 \|\mu\|_s^2
 =a(v_0,q_\mu)
 \lesssim
 C_\pi\sqrt{1+\Gamma}\,\|v_0\|_a\|\mu\|_s,
\]
and hence
\[
 \|\mu\|_s^2
 \lesssim C_\pi^2(1+\Gamma)\|v_0\|_a^2.
\]

Taking \(q=v_0\) also gives
\(s(\mu,\pi v_0)=\|v_0\|_a^2\).
Since the \(\psi^i\) have disjoint coarse-block supports, it follows that
\begin{equation}
 \begin{aligned}
 \sum_i\|v_i\|_a^2
 &\leq\tfrac14\|\psi\|_s^2
 =\tfrac14\bigl(
 \|\pi v_0\|_s^2+2\|v_0\|_a^2+\|\mu\|_s^2
 \bigr)\\
 &\lesssim
 s(v_0,v_0)+C_\pi^2(1+\Gamma)a(v_0,v_0).
 \end{aligned}
 \label{eq:coarse_block_stable_summation}
\end{equation}

It remains to bound \(s\) in terms of \(a\).
For a discrete velocity \(\mathbf v_h\) with coefficient
vector \(\mathbf y\), quadrature equivalence and the
discrete inf-sup condition give
\[
 a(q,q)
 =\sup_{\mathbf y\ne0}
 \frac{(q^TB\mathbf y)^2}{\mathbf y^TM\mathbf y}
 \gtrsim\mathbb{K}_{\min}
 \sup_{\mathbf v_h\ne0}
 \frac{(q,\operatorname{div}\mathbf v_h)_{L^2}^2}
      {\|\mathbf v_h\|_{L^2}^2}
 \gtrsim\mathbb{K}_{\min}\|q\|_{L^2}^2.
\]

The definition of \(s\) then gives
\begin{equation}
 s(q,q)
 \lesssim H^{-2}\mathbb{K}_{\max}\|q\|_{L^2}^2
 \lesssim H^{-2}
 \frac{\mathbb{K}_{\max}}{\mathbb{K}_{\min}}a(q,q).
 \label{eq:auxiliary_energy_schur_comparison}
\end{equation}

Combining \eqref{eq:auxiliary_energy_schur_comparison}
with \eqref{eq:coarse_block_stable_summation} yields
\[
 \sum_i\|v_i\|_a^2
 \lesssim
 \left(C_\pi^2(1+\Gamma)
       +H^{-2}\frac{\mathbb{K}_{\max}}{\mathbb{K}_{\min}}\right)
 \|v_0\|_a^2.
\]
Substituting this bound into
\eqref{eq:collective_error_block_sum} and using
\(\|e\|_a\leq\|e\|_g\) proves the lemma.
\end{proof}

\subsection{Corrector localization}

The ideal corrector \(A_i^{-1}r\) is \(g\)-harmonic outside \(K_i\).
The cutoff argument in
Lemma~\ref{lemma:relaxed_basis_localization} therefore applies,
with the initial exterior energy bounded by
\(\|A_i^{-1}r\|_g^2\), and gives the following estimate.

\begin{lemma}
\label{lemma:single_corrector_localization}
For every \(r\in Q_h\) and \(\ell\geq2\),
\begin{equation}
 \|(A_i^{-1}-A_{i,\mathrm{ms}}^{-1})r\|_g^2
 \lesssim
 (1+\Lambda^{-1})
 \theta^{\lfloor(\ell-2)/3\rfloor}
 \|A_i^{-1}r\|_g^2,
 \qquad i=1,\ldots,N_c,
 \label{eq:single_corrector_localization}
\end{equation}
where \(\theta\) is defined by
\eqref{eq:relaxed_basis_decay_factor}.
\end{lemma}

Combining the local estimates requires controlling both the
overlap of the patches and the sum of the ideal corrector
energies. This gives the following bound for the assembled
operator.

\begin{lemma}
\label{lemma:collective_corrector_localization}
There exists a constant \(C>0\), depending only on the mesh
regularity and coarse quasi-uniformity constants, such that
for \(\ell\geq2\),
\begin{equation}
 \|(C_{\mathrm{ms}}-G^{-1})r\|_g^2
 \leq\eta_{\mathrm{loc}}^2 (G^{-1}r,r),
 \qquad r\in Q_h,
 \label{eq:collective_corrector_localization}
\end{equation}
where
\begin{equation}
 \eta_{\mathrm{loc}}^2\coloneqq
 C(\ell+1)^d(1+\Lambda^{-1})^3
 \left[
 1+\max_{\substack{K\in\mathcal T_H\\ \tau\subset K}}
 \left(\frac{H_K}{h_\tau}\right)^2
 \right]
 \theta^{\lfloor(\ell-2)/3\rfloor}.
 \label{eq:relative_corrector_error}
\end{equation}
\end{lemma}

\begin{proof}
Applying the overlap argument from
Lemma~\ref{lemma:collective_offline_localization} and using
Lemma~\ref{lemma:single_corrector_localization}, we obtain
\begin{equation}
 \|(C_{\mathrm{ms}}-G^{-1})r\|_g^2
 \lesssim
 (\ell+1)^d(1+\Lambda^{-1})^2
 \theta^{\lfloor(\ell-2)/3\rfloor}
 \sum_{i=1}^{N_c}\|A_i^{-1}r\|_g^2.
 \label{eq:collective_corrector_block_sum}
\end{equation}

It remains to bound the corrector energies.
Lemma~\ref{lemma:spectral_estimate_kernel} and the
\(s\)-orthogonality of \(\pi\) give
\[
 s(q,q)\leq(1+\Lambda^{-1})g(q,q),
 \qquad q\in Q_h.
\]

The vertex estimate in
Lemma~\ref{lemma:local_vertex_scaling} and the
\(s\)-contractivity of \(\pi\) also yield
\[
\begin{aligned}
g(q,q)\lesssim
 \left[
 1+\max_{\substack{K\in\mathcal T_H\\ \tau\subset K}}
 \left(\frac{H_K}{h_\tau}\right)^2
 \right]s(q,q).
\end{aligned}
\]

By the blockwise structure of $s$ and the
dual-norm characterization, we have
\[
\begin{aligned}
 \sum_{i=1}^{N_c}\|A_i^{-1}r\|_g^2
 &\leq(1+\Lambda^{-1})
 \sum_{i=1}^{N_c}
 \sup_{0\ne q\in Q_h(K_i)}
 \frac{(\int_{K_i} rq)^2}{s_i(q,q)}\\
 &=(1+\Lambda^{-1})
 \sup_{0\ne q\in Q_h}
 \frac{(r,q)^2}{s(q,q)}\\
 &\lesssim(1+\Lambda^{-1})
 \left[
 1+\max_{\substack{K\in\mathcal T_H\\ \tau\subset K}}
 \left(\frac{H_K}{h_\tau}\right)^2
 \right](G^{-1}r,r).
\end{aligned}
\]
Combining this estimate with
\eqref{eq:collective_corrector_block_sum} proves the result.
\end{proof}

\subsection{Spectral bounds}

We combine the coarse-space and corrector localization estimates
to establish spectral bounds for the localized preconditioner.

\begin{theorem}
\label{theorem:multiscale_preconditioner_spectral_equivalence}
For \(\ell\geq2\), the operator \(P_{\mathrm{ms}}^{-1}\)
is \(L^2\)-symmetric, and \(P_{\mathrm{ms}}^{-1}A\)
is self-adjoint in the \(a\)-inner product. Moreover,
\[
 a(P_{\mathrm{ms}}^{-1}Aq,q)\leq a(q,q),
 \qquad q\in Q_h.
\]

If \(\ell\) is chosen sufficiently large that
\(\eta_{\mathrm{off}}<1\) and \(\eta_{\mathrm{loc}}<1\),
then \(P_{\mathrm{ms}}^{-1}\) is positive definite, and
\begin{equation}
 (1-\eta_{\mathrm{off}}^2)(1-\eta_{\mathrm{loc}}^2)a(q,q)
 \leq a(P_{\mathrm{ms}}^{-1}Aq,q),
 \qquad q\in Q_h.
 \label{eq:multiscale_preconditioner_spectral_bound}
\end{equation}
Consequently, the spectral condition number satisfies
\[
 \operatorname{cond}(P_{\mathrm{ms}}^{-1}A)
 \leq
 \frac{1}
 {(1-\eta_{\mathrm{off}}^2)(1-\eta_{\mathrm{loc}}^2)}.
\]
\end{theorem}

\begin{proof}
The coarse variational problem gives
\[
 (A_{0,\mathrm{ms}}^{-1}r,t)
 =a(A_{0,\mathrm{ms}}^{-1}r,A_{0,\mathrm{ms}}^{-1}t)
 =(r,A_{0,\mathrm{ms}}^{-1}t),
 \qquad r,t\in Q_h.
\]
Thus \(A_{0,\mathrm{ms}}^{-1}\) is \(L^2\)-symmetric.
By \eqref{eq:localized_symmetric_correction},
\(G_{\mathrm{ms}}^{-1}\) is also \(L^2\)-symmetric.
Since the two outer factors in
\eqref{eq:localized_preconditioner} are \(L^2\)-adjoints,
\(P_{\mathrm{ms}}^{-1}\) is \(L^2\)-symmetric. Consequently,
\[
 a(P_{\mathrm{ms}}^{-1}Aq,v)
 =(P_{\mathrm{ms}}^{-1}Aq,Av)
 =(Aq,P_{\mathrm{ms}}^{-1}Av)
 =a(q,P_{\mathrm{ms}}^{-1}Av),
\]
so \(P_{\mathrm{ms}}^{-1}A\) is self-adjoint in the
\(a\)-inner product.

For \(r\in Q_h\), the symmetric correction satisfies
\begin{equation}
 \begin{aligned}
 (G_{\mathrm{ms}}^{-1}r,r)
 &=2(r,C_{\mathrm{ms}}r)
   -g(C_{\mathrm{ms}}r,C_{\mathrm{ms}}r)\\
 &=(G^{-1}r,r)
   -\|(C_{\mathrm{ms}}-G^{-1})r\|_g^2.
 \end{aligned}
 \label{eq:localized_corrector_defect}
\end{equation}
In particular,
\[
 (G_{\mathrm{ms}}^{-1}r,r)\leq(G^{-1}r,r).
\]

For \(q\in Q_h\), set
\[
 q_0=A_{0,\mathrm{ms}}^{-1}Aq,
 \qquad
 q_\perp=(I-A_{0,\mathrm{ms}}^{-1}A)q.
\]
By Lemma~\ref{lemma:coarse_space_projections},
\(q_0\in Q_{\mathrm{ms}}\) and
\(q_\perp\perp_a Q_{\mathrm{ms}}\), so
\[
 \|q\|_a^2=\|q_0\|_a^2+\|q_\perp\|_a^2.
\]
Using
\((I-AA_{0,\mathrm{ms}}^{-1})Aq=Aq_\perp\)
in \eqref{eq:localized_preconditioner}, we obtain
\begin{equation}
 a(P_{\mathrm{ms}}^{-1}Aq,q)
 =\|q_0\|_a^2
 +(G_{\mathrm{ms}}^{-1}Aq_\perp,Aq_\perp).
 \label{eq:preconditioned_energy_decomposition}
\end{equation}

Set \(w=G^{-1}Aq_\perp\). Its variational equation gives
\[
 \|w\|_g^2
 =a(q_\perp,w)
 \leq\|q_\perp\|_a\|w\|_g.
\]
Hence
\[
 (G_{\mathrm{ms}}^{-1}Aq_\perp,Aq_\perp)
 \leq(G^{-1}Aq_\perp,Aq_\perp)
 =\|w\|_g^2
 \leq\|q_\perp\|_a^2.
\]
Substitution into
\eqref{eq:preconditioned_energy_decomposition} yields
\[
 a(P_{\mathrm{ms}}^{-1}Aq,q)
 \leq\|q_0\|_a^2+\|q_\perp\|_a^2
 =\|q\|_a^2.
\]

We now establish the lower bound. Set
\[
 v_0=A_0^{-1}Aq_\perp,\qquad
 z=q_\perp-v_0.
\]
The ideal orthogonal decomposition gives
\(z\in\widetilde Q\) and \(a(v_0,z)=0\). Therefore,
\[
 \|z\|_g^2=\|z\|_a^2
 =\|q_\perp\|_a^2-\|v_0\|_a^2,
\]
and the equation for \(w\) gives
\[
 \|z\|_a^2
 =a(q_\perp,z)
 =g(w,z)
 \leq\|w\|_g\|z\|_a.
\]
It follows that
\[
 (G^{-1}Aq_\perp,Aq_\perp)
 =\|w\|_g^2
 \geq\|q_\perp\|_a^2-\|v_0\|_a^2.
\]

Let \(v_{\mathrm{ms}}\) be the localized coarse function
with the same basis coefficients as \(v_0\).
The ideal projection property and
\(q_\perp\perp_a Q_{\mathrm{ms}}\) imply
\[
 \|v_0\|_a^2
 =a(q_\perp,v_0-v_{\mathrm{ms}})
 \leq
 \eta_{\mathrm{off}}\|q_\perp\|_a\|v_0\|_a,
\]
where the inequality follows from
Lemma~\ref{lemma:collective_offline_localization}.
Thus
\(\|v_0\|_a\leq
\eta_{\mathrm{off}}\|q_\perp\|_a\), and
\[
 (G^{-1}Aq_\perp,Aq_\perp)
 \geq
 (1-\eta_{\mathrm{off}}^2)\|q_\perp\|_a^2.
\]

By \eqref{eq:localized_corrector_defect} and
Lemma~\ref{lemma:collective_corrector_localization},
\[
 (G_{\mathrm{ms}}^{-1}r,r)
 \geq
 (1-\eta_{\mathrm{loc}}^2)(G^{-1}r,r).
\]
Since \(\eta_{\mathrm{off}}<1\) and
\(\eta_{\mathrm{loc}}<1\), combining the preceding
estimates gives
\[
 (G_{\mathrm{ms}}^{-1}Aq_\perp,Aq_\perp)
 \geq
 (1-\eta_{\mathrm{off}}^2)(1-\eta_{\mathrm{loc}}^2)
 \|q_\perp\|_a^2.
\]
Using \eqref{eq:preconditioned_energy_decomposition}
and the orthogonality of \(q_0\) and \(q_\perp\)
proves the lower bound in
\eqref{eq:multiscale_preconditioner_spectral_bound}.

The lower bound is positive for every nonzero \(q\).
For \(r\ne0\), taking \(q=A^{-1}r\) therefore gives
\[
 (P_{\mathrm{ms}}^{-1}r,r)
 =a(P_{\mathrm{ms}}^{-1}Aq,q)>0.
\]
Hence \(P_{\mathrm{ms}}^{-1}\) is positive definite.
The spectral condition-number bound follows from
\(a\)-self-adjointness and the Rayleigh quotient.
\end{proof}

\section{Numerical examples}
\label{sec:numerical_examples}

In this section, we investigate how permeability contrast and
oversampling affect the convergence and computational cost of the
localized hybrid Schwarz preconditioner, denoted by CEM, for the
MFMFE pressure Schur complement. The test problems are posed on
\(\Omega=(0,1)^d\), \(d=2,3\), with homogeneous Dirichlet pressure
conditions. The source \(f\) is \(1\) on \([1/8,3/16]^d\), \(-1\)
on \([13/16,7/8]^d\), and zero elsewhere.

\begin{figure}[!htb]
\centering
\begin{subfigure}[b]{0.31\linewidth}
\centering
\includegraphics[width=\linewidth]{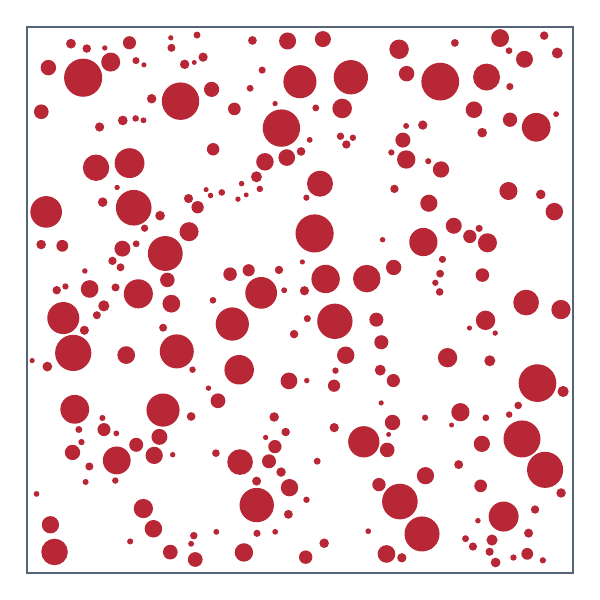}
\caption{Model~1}
\end{subfigure}\hfill
\begin{subfigure}[b]{0.31\linewidth}
\centering
\includegraphics[width=\linewidth]{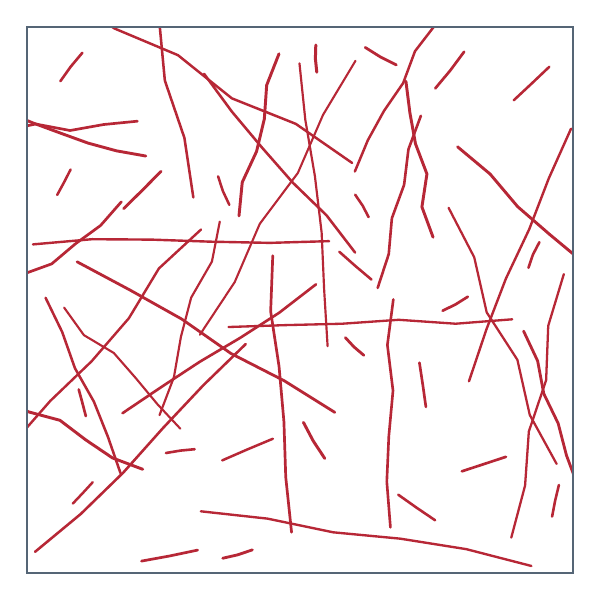}
\caption{Model~2}
\end{subfigure}\hfill
\begin{subfigure}[b]{0.31\linewidth}
\centering
\includegraphics[width=\linewidth]{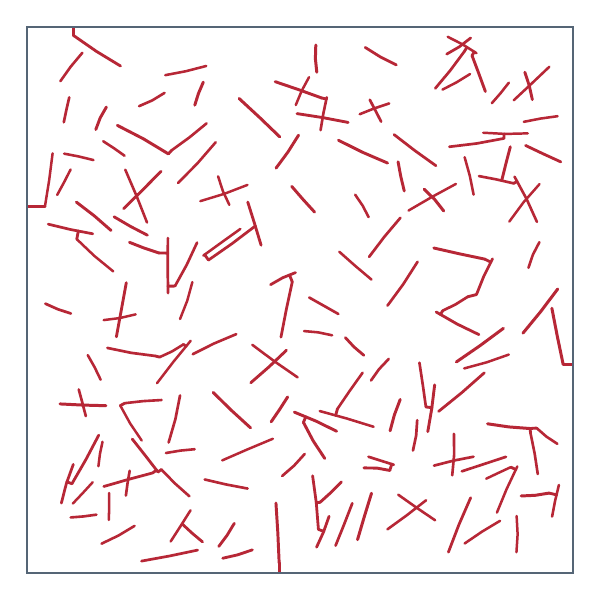}
\caption{Model~3}
\end{subfigure}
\begin{subfigure}[b]{0.31\linewidth}
\centering
\includegraphics[width=\linewidth]{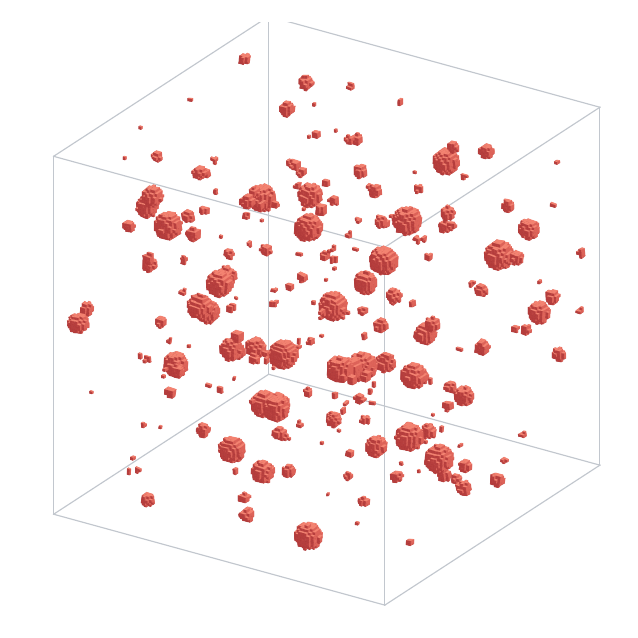}
\caption{Model~4}
\end{subfigure}\hfill
\begin{subfigure}[b]{0.31\linewidth}
\centering
\includegraphics[width=\linewidth]{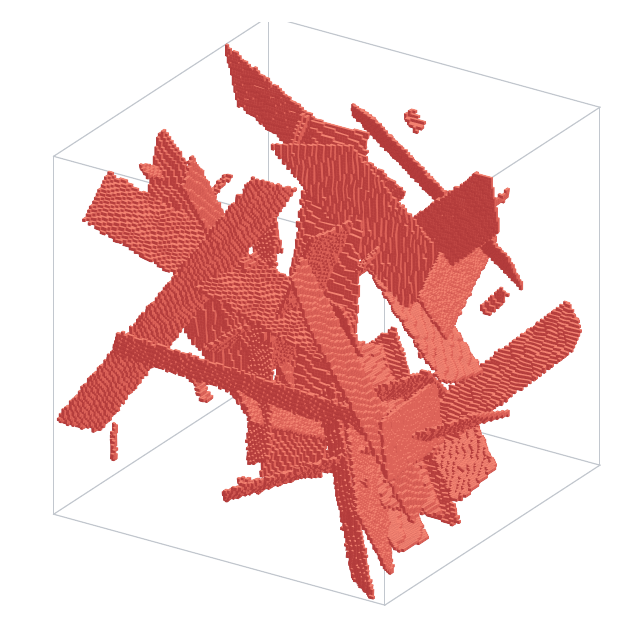}
\caption{Model~5}
\end{subfigure}\hfill
\begin{subfigure}[b]{0.31\linewidth}
\centering
\includegraphics[width=\linewidth]{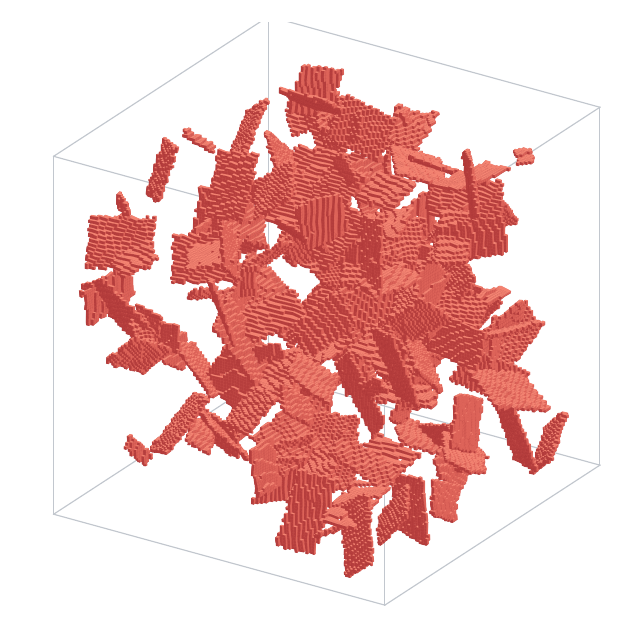}
\caption{Model~6}
\end{subfigure}
\caption{Prescribed high-permeability regions in Models~1--6.}
\label{fig:models}
\end{figure}

For each model in Figure~\ref{fig:models}, let \(D_h\) be the union
of the fine cells marked as inclusions or fractures. On each fine
cell \(\tau\), the permeability tensor is defined by
\[
(\mathbb{K}_\tau)_{mn} =
\begin{cases}
\eta, & m=n \text{ and } \tau\subset D_h,\\
1, & m=n \text{ and } \tau\not\subset D_h,\\
1/4, & m\ne n.
\end{cases}
\]
We test \(\eta\in\{1,10^2,10^4,10^6,10^8\}\). On each coarse
block \(K_i\), we count the connected components of the marked fine
cells within the block, using shared edges in two dimensions and
shared faces in three dimensions. If this count is \(c_i\), we set
\(J_i=1+c_i\) and retain the eigenfunctions associated with the
\(J_i\) smallest local eigenvalues. This choice is motivated by
the relation between connected high-permeability components and
small local eigenvalues, analyzed in \cite{galvis2010domain} and
illustrated numerically in \cite{ye2024robust}. For each model, we
use the same geometric marking and the same values of \(J_i\) at all
contrasts, including the homogeneous case \(\eta=1\).

We compare CEM with a two-level additive Schwarz preconditioner
(ASM). ASM uses the coarse blocks as nonoverlapping subdomains
and their indicator functions as coarse basis functions. For the
pressure matrix \(A\), the Galerkin coarse matrix is \(Z^TAZ\)
and the local matrices are \(R_iAR_i^T\), where the columns of
\(Z\) are the coarse-block indicator vectors and \(R_i\) restricts
a fine-grid vector to \(K_i\). ASM adds the coarse and local
corrections computed from the same residual. For CEM,
\(\ell_{\mathrm{off}}\) and \(\ell_{\mathrm{loc}}\) denote the
oversampling depths for the coarse basis functions and residual
correctors, respectively. In two dimensions, we set
\(\ell_{\mathrm{off}}=\ell_{\mathrm{loc}}=\ell\),
whereas in three dimensions, we investigate different
combinations of \(\ell_{\mathrm{off}}\) and
\(\ell_{\mathrm{loc}}\).
For both preconditioners, we solve the pressure system with PCG
from a zero initial guess and stop when
\(\|r_k\|_2/\|r_0\|_2<10^{-8}\). All runs use 64 MPI ranks with
one BLAS thread per rank. The setup time includes assembly of
the pressure matrix, construction of the coarse space, and
preparation of the coarse and local solvers. The iteration time
covers the entire PCG solve. We report the maximum wall-clock
time across MPI ranks for each phase and sum the two reported
times to obtain the total time.

\begin{figure}[!htb]
\centering
\includegraphics[width=\linewidth]{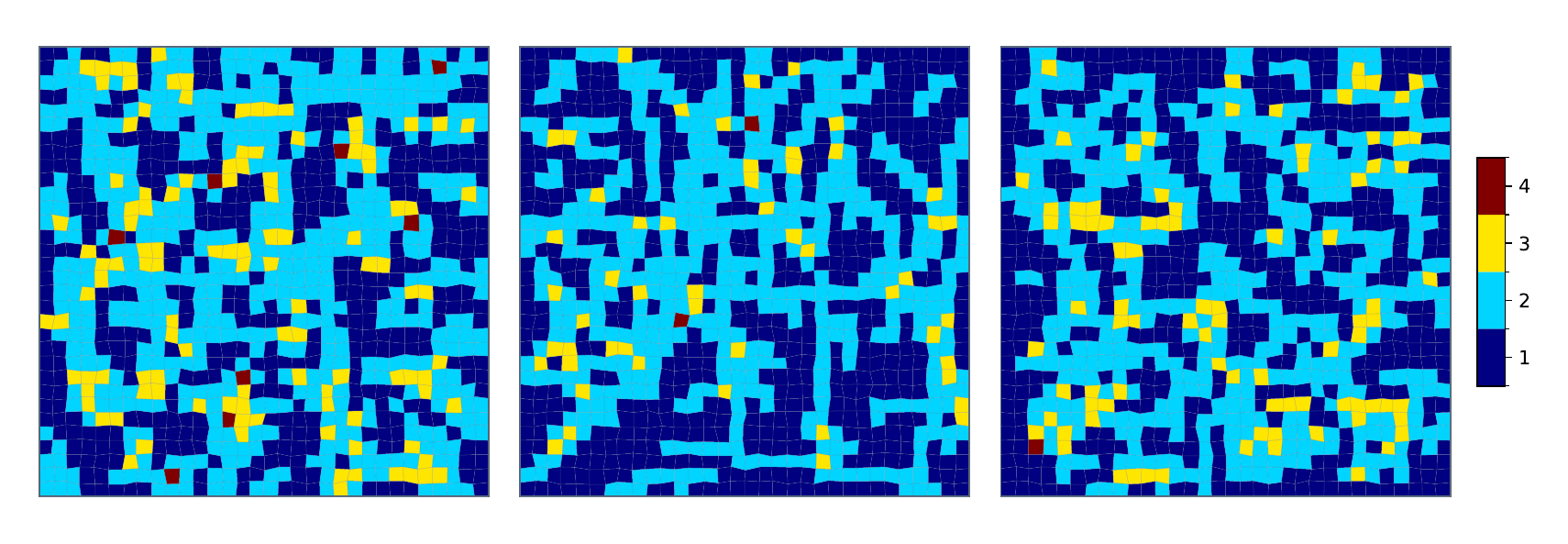}
\caption{Retained auxiliary modes per coarse block in Models~1--3.}
\label{fig:Jis}
\end{figure}

In two dimensions, Models~1--3 contain circular inclusions,
a network of long fractures, and short fractures, respectively.
We use nested meshes of general quadrilaterals with \(262144\)
fine cells and \(1024\) coarse cells. The blockwise mode counts
in Figure~\ref{fig:Jis} give CEM coarse-space dimensions of
\(1781\), \(1597\), and \(1656\), respectively.
Table~\ref{tab:asm_cemdd_2d} shows that, at \(\eta=10^8\),
increasing the common oversampling depth \(\ell\) from \(2\)
to \(5\) reduces the CEM iteration counts from \(27\), \(20\),
and \(224\) to two in all three models. This trend is consistent
with the exponential decay of the localization error bounds
for the coarse basis functions and residual correctors.
At this contrast, CEM with \(\ell=3\) converges in \(2\) and
\(4\) iterations for Models~1 and~2, with total times of \(1.93\)
and \(2.20\) seconds, respectively. For Model~3, increasing
\(\ell\) from \(3\) to \(4\) reduces the iteration count from
\(27\) to \(5\) and the total time from \(4.66\) to \(3.65\)
seconds. The latter is the lowest total time among the tested
depths for Model~3. The ASM iteration counts for Models~1--3
are \(3548\), \(1601\), and \(4012\), with total times of \(8.19\),
\(3.74\), and \(9.48\) seconds, respectively.

\begin{table}[!htb]
\centering
\caption{Comparison of ASM and CEM for Models~1--3.
Each entry gives the iteration count followed by the setup and
iteration times in seconds.
For CEM, \(\ell_{\mathrm{off}}=\ell_{\mathrm{loc}}=\ell\).}
\label{tab:asm_cemdd_2d}
\small
\newcommand{\asmcemEntry}[3]{%
  \(#1\;\)\makebox[5.3em][l]{\((#2,#3)\)}%
}
\setlength{\tabcolsep}{3pt}
\renewcommand{\arraystretch}{1.06}
\begin{tabular*}{\linewidth}{@{\extracolsep{\fill}}cccrrr@{}}
\hline\noalign{\vskip 1.5pt}
\(\eta\) & Method & \(\ell\)
         & \multicolumn{1}{c}{Model~1}
         & \multicolumn{1}{c}{Model~2}
         & \multicolumn{1}{c}{Model~3} \\[1.5pt]
\hline\noalign{\vskip 1.5pt}
\(10^0\) & ASM & --
         & \asmcemEntry{106}{0.08}{0.24}
         & \asmcemEntry{106}{0.12}{0.26}
         & \asmcemEntry{106}{0.23}{0.27} \\
         & CEM &  1
         & \asmcemEntry{11}{0.54}{0.25}
         & \asmcemEntry{11}{0.57}{0.24}
         & \asmcemEntry{11}{0.67}{0.24} \\[1.5pt]
\hline\noalign{\vskip 1.5pt}
\(10^2\) & ASM & --
         & \asmcemEntry{378}{0.08}{0.84}
         & \asmcemEntry{226}{0.12}{0.52}
         & \asmcemEntry{275}{0.23}{0.62} \\
         & CEM &  1
         & \asmcemEntry{19}{0.54}{0.41}
         & \asmcemEntry{14}{0.57}{0.31}
         & \asmcemEntry{13}{0.69}{0.28} \\[1.5pt]
\hline\noalign{\vskip 1.5pt}
\(10^4\) & ASM & --
         & \asmcemEntry{1504}{0.08}{3.30}
         & \asmcemEntry{1202}{0.12}{2.60}
         & \asmcemEntry{1478}{0.23}{3.22} \\
         & CEM &  2
         & \asmcemEntry{5}{1.04}{0.26}
         & \asmcemEntry{5}{1.06}{0.26}
         & \asmcemEntry{7}{1.18}{0.36} \\
         & CEM &  3
         & \asmcemEntry{2}{1.73}{0.20}
         & \asmcemEntry{3}{1.73}{0.32}
         & \asmcemEntry{3}{1.86}{0.37} \\
         & CEM &  4
         & \asmcemEntry{2}{2.74}{0.33}
         & \asmcemEntry{2}{2.72}{0.32}
         & \asmcemEntry{2}{2.83}{0.32} \\[1.5pt]
\hline\noalign{\vskip 1.5pt}
\(10^6\) & ASM & --
         & \asmcemEntry{2519}{0.08}{5.67}
         & \asmcemEntry{1356}{0.12}{2.98}
         & \asmcemEntry{2814}{0.23}{6.41} \\
         & CEM &  2
         & \asmcemEntry{12}{1.04}{0.62}
         & \asmcemEntry{11}{1.06}{0.57}
         & \asmcemEntry{40}{1.18}{2.15} \\
         & CEM &  3
         & \asmcemEntry{2}{1.74}{0.20}
         & \asmcemEntry{3}{1.73}{0.33}
         & \asmcemEntry{6}{1.86}{0.70} \\
         & CEM &  4
         & \asmcemEntry{2}{2.73}{0.33}
         & \asmcemEntry{2}{2.72}{0.32}
         & \asmcemEntry{3}{2.84}{0.49} \\
         & CEM &  5
         & \asmcemEntry{2}{4.06}{0.49}
         & \asmcemEntry{1}{3.97}{0.24}
         & \asmcemEntry{2}{4.11}{0.48} \\[1.5pt]
\hline\noalign{\vskip 1.5pt}
\(10^8\) & ASM & --
         & \asmcemEntry{3548}{0.08}{8.11}
         & \asmcemEntry{1601}{0.12}{3.62}
         & \asmcemEntry{4012}{0.23}{9.25} \\
         & CEM &  2
         & \asmcemEntry{27}{1.04}{1.48}
         & \asmcemEntry{20}{1.07}{1.03}
         & \asmcemEntry{224}{1.18}{11.92} \\
         & CEM &  3
         & \asmcemEntry{2}{1.73}{0.20}
         & \asmcemEntry{4}{1.73}{0.47}
         & \asmcemEntry{27}{1.86}{2.80} \\
         & CEM &  4
         & \asmcemEntry{2}{2.73}{0.33}
         & \asmcemEntry{2}{2.73}{0.32}
         & \asmcemEntry{5}{2.84}{0.81} \\
         & CEM &  5
         & \asmcemEntry{2}{4.07}{0.49}
         & \asmcemEntry{2}{3.97}{0.48}
         & \asmcemEntry{2}{4.11}{0.48} \\
         & CEM &  6
         & \asmcemEntry{2}{5.83}{0.67}
         & \asmcemEntry{2}{5.69}{0.67}
         & \asmcemEntry{2}{5.82}{0.67} \\[1.5pt]
\hline
\end{tabular*}
\end{table}

\begin{table}[!htb]
\centering
\caption{Comparison of ASM and CEM for Models~4--6.
Each entry gives the iteration count followed by the setup and
iteration times in seconds.
For CEM, \(\ell_{\mathrm{loc}}=1\).}
\label{tab:asm_cemdd_3d}
\small
\newcommand{\asmcemEntry}[3]{%
  \(#1\;\)\makebox[6.3em][l]{\((#2,#3)\)}%
}
\setlength{\tabcolsep}{3pt}
\renewcommand{\arraystretch}{1.06}
\begin{tabular*}{\linewidth}{@{\extracolsep{\fill}}cccrrr@{}}
\hline\noalign{\vskip 1.5pt}
\(\eta\) & Method & \(\ell_{\mathrm{off}}\)
         & \multicolumn{1}{c}{Model~4}
         & \multicolumn{1}{c}{Model~5}
         & \multicolumn{1}{c}{Model~6} \\[1.5pt]
\hline\noalign{\vskip 1.5pt}
\(10^0\) & ASM & --
         & \asmcemEntry{53}{0.51}{0.76}
         & \asmcemEntry{53}{0.51}{0.72}
         & \asmcemEntry{53}{0.51}{0.71} \\
         & CEM &  1
         & \asmcemEntry{5}{17.14}{3.68}
         & \asmcemEntry{6}{19.03}{4.45}
         & \asmcemEntry{5}{18.87}{3.71} \\[1.5pt]
\hline\noalign{\vskip 1.5pt}
\(10^2\) & ASM & --
         & \asmcemEntry{109}{0.52}{1.56}
         & \asmcemEntry{86}{0.52}{1.25}
         & \asmcemEntry{89}{0.52}{1.29} \\
         & CEM &  1
         & \asmcemEntry{6}{17.15}{4.41}
         & \asmcemEntry{7}{18.98}{5.20}
         & \asmcemEntry{8}{18.88}{5.96} \\[1.5pt]
\hline\noalign{\vskip 1.5pt}
\(10^4\) & ASM & --
         & \asmcemEntry{458}{0.52}{6.50}
         & \asmcemEntry{394}{0.52}{5.75}
         & \asmcemEntry{625}{0.53}{9.09} \\
         & CEM &  1
         & \asmcemEntry{24}{17.15}{17.68}
         & \asmcemEntry{15}{18.94}{11.19}
         & \asmcemEntry{36}{18.89}{26.99} \\
         & CEM &  2
         & \asmcemEntry{4}{37.92}{3.21}
         & \asmcemEntry{6}{50.76}{5.09}
         & \asmcemEntry{6}{50.78}{5.07} \\[1.5pt]
\hline\noalign{\vskip 1.5pt}
\(10^6\) & ASM & --
         & \asmcemEntry{716}{0.51}{10.10}
         & \asmcemEntry{578}{0.53}{8.63}
         & \asmcemEntry{2887}{0.50}{38.42} \\
         & CEM &  1
         & \asmcemEntry{117}{17.16}{85.85}
         & \asmcemEntry{62}{18.96}{46.24}
         & \asmcemEntry{225}{18.94}{166.87} \\
         & CEM &  2
         & \asmcemEntry{4}{38.74}{3.25}
         & \asmcemEntry{7}{50.09}{5.95}
         & \asmcemEntry{32}{51.09}{26.80} \\
         & CEM &  3
         & \asmcemEntry{4}{106.66}{3.51}
         & \asmcemEntry{5}{145.47}{4.75}
         & \asmcemEntry{7}{146.93}{6.55} \\[1.5pt]
\hline\noalign{\vskip 1.5pt}
\(10^8\) & ASM & --
         & \asmcemEntry{982}{0.51}{13.64}
         & \asmcemEntry{770}{0.51}{10.23}
         & \asmcemEntry{4935}{0.51}{67.32} \\
         & CEM &  1
         & \asmcemEntry{201}{17.17}{146.81}
         & \asmcemEntry{172}{19.04}{128.88}
         & \asmcemEntry{584}{18.95}{432.55} \\
         & CEM &  2
         & \asmcemEntry{7}{38.90}{5.52}
         & \asmcemEntry{18}{51.15}{15.16}
         & \asmcemEntry{195}{51.21}{164.04} \\
         & CEM &  3
         & \asmcemEntry{7}{107.04}{6.08}
         & \asmcemEntry{6}{145.00}{5.74}
         & \asmcemEntry{35}{146.85}{33.09} \\[1.5pt]
\hline
\end{tabular*}
\end{table}

In three dimensions, we choose the oversampling depths for
the coarse basis functions and residual correctors
independently. We fix \(\ell_{\mathrm{loc}}=1\) to keep the
corrector patches small and vary \(\ell_{\mathrm{off}}\) to
examine the effect of enlarging the basis patches. Models~4--6
contain spherical inclusions, a network of long fractures,
and short fractures, respectively. We use nested hexahedral
meshes with \(2097152\) fine cells and \(32768\) coarse cells.
The CEM coarse-space dimensions are \(33766\), \(38693\), and
\(39113\), respectively. Table~\ref{tab:asm_cemdd_3d} shows
that, at \(\eta=10^8\), increasing \(\ell_{\mathrm{off}}\)
from \(1\) to \(3\) reduces the CEM iteration counts from
\(201\), \(172\), and \(584\) to \(7\), \(6\), and \(35\),
respectively. The corresponding ASM counts are \(982\),
\(770\), and \(4935\). At \(\ell_{\mathrm{off}}=3\), the
CEM iteration times are \(6.08\), \(5.74\), and \(33.09\)
seconds, compared with \(13.64\), \(10.23\), and \(67.32\)
seconds for ASM. The higher CEM setup cost gives ASM a
shorter total time for a single solve in every reported
three-dimensional test.

The decrease in iteration counts with additional oversampling is
consistent with the localization analysis. For repeated solves with
a fixed pressure matrix, both methods can reuse their setup.
Using the measured single-solve times, we estimate the cost of
\(m\) solves by \(T_{\mathrm{setup}}+mT_{\mathrm{iter}}\), assuming
comparable iteration times across right-hand sides. At \(\eta=10^8\)
with \(\ell_{\mathrm{off}}=3\), the estimated total time for CEM
first falls below that for ASM at \(15\), \(33\), and \(5\) solves
for Models~4--6, respectively. For Model~4,
\(\ell_{\mathrm{off}}=2\) also gives seven iterations and lowers
the estimated crossover to five solves.

\section{Conclusion}

We have developed a two-level hybrid Schwarz preconditioner for
the pressure Schur complement arising from the locally conservative
MFMFE discretization of Darcy flow. An energy-orthogonal
decomposition shows that the ideal preconditioner exactly inverts
this Schur complement. Using the vertex decomposition of the Schur
energy, we prove that the localization errors of the coarse basis
functions and residual correctors decay exponentially with their
respective oversampling depths. These estimates give sufficient
conditions for positive definiteness of the localized preconditioner
and an upper bound on the spectral condition number of the
preconditioned operator.
In the numerical experiments, CEM required fewer PCG iterations
than ASM. At high permeability contrast, CEM with suitable
oversampling reduced the total time, including setup, in the
two-dimensional tests and the PCG solve time in the three-dimensional
tests. For a single three-dimensional pressure solve, ASM had a
shorter total time because of its lower setup cost. For repeated
solves with a fixed pressure matrix, both methods can reuse their
setup. In cases where CEM reduced the PCG solve time, timing
estimates suggest that the cumulative savings can outweigh its
additional setup cost over sufficiently many solves.

\bibliographystyle{siamplain}
\bibliography{references}
\end{document}